\documentclass[11pt]{amsart}
\usepackage{colonequals}
\usepackage{stmaryrd}
\usepackage{amssymb,amsmath,amsthm,newlfont,enumerate}
\usepackage{bbold}
\usepackage{a4wide}
\usepackage{enumitem}

\usepackage{tikz}
\usetikzlibrary{positioning}
\usepackage[%
colorlinks, hyperindex, plainpages=false, bookmarksopen, bookmarksnumbered, pdfusetitle,  linkcolor=blue, citecolor=blue ]{hyperref}

\newtheorem{theorem}{Theorem}%

\newtheorem{theo}{Theorem}[section]
\newtheorem{propo}{Proposition}[section]
\newtheorem{lemma}{Lemma}[section]

\newtheorem{deft}{Definition}[section]

\newtheorem{exams}{Examples}[section]
\newtheorem{remk}{Remark}[section]

\newcommand{\RR}{\mathbb{R}}

\title[\textit{Orlicz Regularity for Elliptic Equations with Measure Data}]{Orlicz Regularity for Elliptic Equations with Measure Data}
\author{J. Bourabiaa, Y. Elmadani, A. Hanine}
\date{\today}
\address{Laboratory of Mathematical Analysis and Applications,
	Mohammed V University in Rabat,
	B.P. 1014, Rabat, Morocco}
\email{jaouad.bourabiaa@gmail.com}
\email{elmadanima@gmail.com}
\email{abhanine@gmail.com}
\begin{document} 
\begin{abstract}
We study the equation \(\mathcal L^*\mu=\nu\) for signed Radon measures \(\mu\) and \(\nu\) in the framework of Orlicz spaces, where \(\mathcal L=\Delta+\mathbf B\cdot\nabla+\mathbf V\). Assuming only local integrability of \(\mathbf B\) and \(\mathbf V\) with respect to \(\mu\), we establish a necessary and sufficient growth condition for \(\mu\) to admit a locally Orlicz-integrable density \(\rho\). Under stronger integrability assumptions on \(\mathbf B\), \(\mathbf V\) and \(\nu\), we obtain a necessary and sufficient growth condition for local boundedness of \(\rho\), even for positive measures. Local Orlicz–Sobolev regularity with an explicit modulus of continuity is also established. For locally uniformly positive densities with \(\nabla\rho/\rho\) in the corresponding local Orlicz class with respect to \(\mu\), we derive \(L^r(\mu)\)-uniqueness of the associated Dirichlet operators for \(1<r\leq2\), and consequently their essential self-adjointness in \(L^2(\mu)\).
\end{abstract}
\maketitle 
\section{Introduction}\label{sec1}
Let \(\Omega\subset\mathbb R^d\), \(d\geq2\), be a nonempty open set, and let
\[
\mathcal L=\Delta+\mathbf B\cdot\nabla+\mathbf V
\]
be a second-order operator of Schrödinger type with a drift \(\mathbf B=(\mathbf B^i)_{i=1}^d:\Omega\to\mathbb R^d\) and a potential \(\mathbf V:\Omega\to\mathbb R\), both measurable. Given signed Radon measures \(\mu\) and \(\nu\) on \(\Omega\), we study the equation \(\mathcal L^*\mu=\nu\), understood in the sense that \(|\mathbf B|,\mathbf V\in L^1_{\mathrm{loc}}(\Omega,\mu)\) and
\begin{equation}\label{eq.1main}
\int_\Omega \mathcal L\zeta\,d\mu
=
\int_\Omega \zeta\,d\nu,
\qquad
\forall\zeta\in C_c^\infty(\Omega),
\end{equation}
where integrability with respect to a signed Radon measure is understood with respect to its total variation measure. Equivalently, in the sense of distributions on \(\Omega\),
\begin{equation}\label{eq:BB}
\Delta\mu=
\sum_{i=1}^{d}\partial_i(\mathbf B^i\mu)
-\mathbf V\mu+\nu.
\end{equation}
No absolute continuity of \(\mu\) is assumed a priori, and the integrability of the coefficients is measured with respect to the unknown measure \(\mu\) itself. Hence \(\mathbf B\) and \(\mathbf V\) need not be locally Lebesgue integrable, and \eqref{eq.1main} cannot, in general, be reduced to the classical theory of weak solutions in Sobolev spaces. Three questions arise naturally: when does \(\mu\) have a density \(\rho\) with respect to Lebesgue measure, what integrability and regularity properties does \(\rho\) possess, and what are the consequences for the operators associated with \(\mu\)?

When \(\mathbf V=0\) and \(\nu=0\), equation \eqref{eq.1main} is the stationary Fokker–Planck–Kolmogorov equation, satisfied in particular, under suitable assumptions, by invariant measures of diffusion processes with drift \(\mathbf B\), up to the normalisation of the diffusion coefficient. Existence, regularity and positivity of densities are basic tools in the study of such measures, of the associated semigroups and of uniqueness problems; see \cite{bogachev2001regularity, bogachev2009elliptic, bogachev2022fokker}.

A second source of motivation is the theory of Dirichlet operators. Let \(\mu=\rho\,dx\) on \(\mathbb R^d\), with \(\rho=\phi^2\) and \(\mathbf B=\nabla\rho/\rho\). For sufficiently regular positive \(\phi\), the operator \(G_\rho=\Delta+\mathbf B\cdot\nabla\), defined on \(C_c^\infty(\mathbb R^d)\), is symmetric in \(L^2(\mathbb R^d,\mu)\). The ground state transformation
\[
\phi(-\mathcal G_\rho)\phi^{-1}
=
-\Delta+\frac{\Delta\phi}{\phi}
\]
identifies \(-\mathcal G_\rho\) on \(L^2(\mathbb R^d,\mu)\) with a Schrödinger operator on \(L^2(\mathbb R^d,dx)\). This is why Dirichlet operators are also called generalised Schrödinger operators. Whether \(\mathcal G_\rho\), initially defined on \(C_c^\infty(\mathbb R^d)\), has a unique extension generating a strongly continuous semigroup on \(L^r(\mathbb R^d,\mu)\) is a classical problem of mathematical physics; see \cite{bogachev1997elliptic, fukushima1981stochastic}.

Moreover, elliptic equations with lower-order terms model diffusion and transport phenomena in physics and in biology, for instance in population dynamics and chemotaxis \cite{arumugam2021keller}. In critical regimes, the scale of Lebesgue spaces may be too coarse to describe the relevant integrability of the coefficients, and Orlicz spaces provide a natural refinement; see \cite{bourabiaa2026schauder}.

A fundamental contribution is due to Bogachev, Krylov and Röckner \cite[Theorem 1(i)]{bogachev1997elliptic}. If \(|\mathbf B|,\mathbf V\in L^1_{\mathrm{loc}}(\Omega,\mu)\), then \(\mu\) has a density \(\rho\in L^p_{\mathrm{loc}}(\Omega)\) for every \(1\leq p<d_c:=d/(d-1)\). For nonnegative measures \(\mu\), the endpoint integrability \(\rho\in L^{d_c}_{\mathrm{loc}}(\Omega)\) holds under the same assumptions; see
\cite[Corollary~3.2(i), p.~942, with \(A=I\)]{bogachev2025regularity}. Higher integrability of the coefficients and of the data improves the integrability of \(\rho\). In the supercritical range \(q>d\), Bogachev, Krylov and Röckner \cite[Theorem 1(iii)(b)]{bogachev1997elliptic} proved that if
\[
|\mathbf B|\in L^q_{\mathrm{loc}}(\Omega,\mu),
\qquad
\mathbf V\in L^{\frac{dq}{d+q}}_{\mathrm{loc}}(\Omega,\mu),
\qquad
\nu\in L^{\frac{dq}{d+q}}_{\mathrm{loc}}(\Omega,dx),
\]
then \(\rho\in H^{1,q}_{\mathrm{loc}}(\Omega)\), and therefore \(\rho\) has a locally Hölder continuous version of order \(1-d/q\).

We denote by \(B_r(x)\) the open ball of radius \(r>0\) centered at \(x\in\mathbb R^d\) and write \(B_r:=B_r(0)\). The integrability condition \(|\mathbf B|\in L^q_{\mathrm{loc}}(\Omega,\mu)\) with \(q<d\) does not ensure local boundedness of \(\rho\), even when \(\mu\geq0\). Indeed, let \(q\in[1,d)\), \(\Omega=B_1\subset\mathbb R^d\), and set
\[
\rho(x)=|x|^{-\alpha},
\qquad
\mathbf B(x)=-\alpha\frac{x}{|x|^2},
\qquad
0<\alpha<d-q.
\]
Since \(\rho\in W^{1,1}(\Omega)\) and \(\mathbf B\rho=\nabla\rho\), the measure \(\mu=\rho\,dx\) satisfies \(\Delta\mu-\operatorname{div}(\mathbf B\mu)=0\) in the sense of distributions. Moreover,
\[
\int_{B_1}|\mathbf B|^q\,d\mu
=
\alpha^q|\mathbb S^{d-1}|
\int_0^1r^{d-1-q-\alpha}\,dr
<\infty.
\]
Thus, \(|\mathbf B|\in L^q(\Omega,\mu)\), while \(\rho\notin L^\infty_{\mathrm{loc}}(\Omega)\). Further developments concern non-constant diffusion matrices, global Sobolev regularity and pointwise bounds for densities; see \cite{bogachev2001regularity, bogachev2006elliptic, metafune2005global}.

A first question is to identify the optimal growth conditions ensuring local Orlicz integrability of the densities of signed measures near the critical exponent \(d_c\). A second question concerns Sobolev regularity and boundedness in the passage from \(q>d\) to the borderline \(q=d\). At the critical exponent \(q=d\), even local boundedness of \(\rho\) may fail. Indeed, let \(\Omega=B_1\subset\mathbb R^d\), \(d\geq2\), and set
\[
\rho(x)=\left(\log\frac{e}{|x|}\right)^\alpha,
\qquad
\mathbf B(x)=
-\alpha\frac{x}{|x|^2\log\frac{e}{|x|}},
\]
where \(1-1/d\leq\alpha<d-1\). Since \(\rho\in W^{1,1}(\Omega)\) and \(\mathbf B\rho=\nabla\rho\), the measure \(\mu=\rho\,dx\) satisfies \(\Delta\mu-\operatorname{div}(\mathbf B\mu)=0\) in the sense of distributions. Moreover,
\[
\int_{B_1}|\mathbf B|^d\,d\mu
=
\alpha^d|\mathbb S^{d-1}|
\int_0^1\frac{1}{r}
\left(\log\frac er\right)^{\alpha-d}dr
=\alpha^d|\mathbb S^{d-1}|
\int_1^\infty t^{\alpha-d}\,dt<\infty,
\]
whereas
\[
\int_{B_1}|\nabla\rho|^d\,dx
=
\alpha^d|\mathbb S^{d-1}|
\int_0^1\frac{1}{r}
\left(\log\frac er\right)^{d(\alpha-1)}dr
=\alpha^d|\mathbb S^{d-1}|
\int_1^\infty t^{d(\alpha-1)}\,dt=+\infty.
\]
Thus, \(|\mathbf B|\in L^d(\Omega,\mu)\), while
\[
\rho\notin W^{1,d}_{\mathrm{loc}}(\Omega),
\qquad
\rho\notin L^\infty_{\mathrm{loc}}(\Omega).
\]
These examples show that the condition \(q>d\) for local boundedness is optimal in the Lebesgue scale, even for nonnegative measures.

Our first objective is to establish the existence of densities of signed measures with refined integrability near the critical exponent \(d_c:=d/(d-1)\). Our second objective concerns local boundedness, Sobolev regularity, and continuity. Inspired by the Schauder–Orlicz-type estimates established in our earlier work \cite{bourabiaa2026schauder}, we seek a rearrangement-invariant space \(X\) for the drift such that
\[
L^{d+\varepsilon}_{\mathrm{loc}}
\subseteq X_{\mathrm{loc}}
\subseteq L^d_{\mathrm{loc}},
\qquad \text{for some }\varepsilon>0,
\]
and a corresponding space \(Y\) such that
\[
|\mathbf B|\in X_{\mathrm{loc}}(\Omega,\mu),
\qquad
\mathbf V\in Y_{\mathrm{loc}}(\Omega,\mu),
\qquad
\nu\in Y_{\mathrm{loc}}(\Omega,dx)
\]
imply that
\[
\rho\in W^1X_{\mathrm{loc}}(\Omega)\cap C(\Omega),
\]
where
\[
W^1X_{\mathrm{loc}}(\Omega)
:=
\left\{
u\in X_{\mathrm{loc}}(\Omega):
|\nabla u|\in X_{\mathrm{loc}}(\Omega)
\right\},
\]
with derivatives understood in the distributional sense.

We address both problems in the framework of Orlicz spaces. For an $N$-function $A$, we denote by $A^*$ its complementary function and set
\[
\mathcal I^{\infty}_{A,1}:=\int^\infty\left(\frac{t}{A(t)}\right)^{\frac1{d-1}}dt.
\]
We begin with the existence and integrability of the density.
\begin{theorem}\label{Thm1}
 Let \(\Omega\subset\mathbb R^d\), \(d\geq2\), be a nonempty open set and let \(\Phi\) be an \(N\)-function satisfying the \(\Delta_2\cap\nabla_2\)-condition. The following assertions are equivalent:
\begin{enumerate}
    \item[(i)] \(\mathcal I_{\Phi^*,1}^{\infty}<\infty.\)
      \item[(ii)] For all signed Radon measures \(\mu\) and \(\nu\) on \(\Omega\) and all measurable functions \(\mathbf B=(\mathbf B^i)_{i=1}^d:\Omega\to\mathbb R^d\) and \(\mathbf V:\Omega\to\mathbb R\)  satisfying
\[
|\mathbf B|,\mathbf V\in L^1_{\mathrm{loc}}(\Omega,\mu)
\]
and \eqref{eq.1main}, the measure \(\mu\) admits a density \(\rho\in L^\Phi_{\mathrm{loc}}(\Omega)\).
\end{enumerate}
\end{theorem}
The critical integrability \(L^{d_c}_{\mathrm{loc}}(\Omega)\) fails in general for signed measures. For nonnegative measures, it holds and is optimal within the Orlicz scale (Remark \ref{remk1}).

For our second result, we work under the following assumptions. Let $\psi$ be an $N$-function satisfying the $\Delta_2\cap\nabla_2$-condition, with lower index $p_\psi^->d/(d-1)$, or equivalently $p_{\psi^*}^+<d$. Following \cite{bourabiaa2026schauder}, we associate with $\psi$ the $N$-function
\[
\gamma:=\big[(\psi^*)_d\big]^*,
\]
where $(\cdot)_d$ denotes the optimal Orlicz--Sobolev conjugate; see \cite{cianchi1996sharp}. The functions $\psi$ and $\gamma$ satisfy
\[
\gamma^{-1}(t)\asymp t^{1/d}\psi^{-1}(t),\qquad t>0.
\]
For $\psi(t)=t^q$ with $q>d$, we recover the classical Lebesgue setting with $\gamma(t)\asymp t^{dq/(d+q)}$. For $d\geq3$, this framework also covers logarithmic and iterated logarithmic refinements of the critical growth $t^d$; see Section \ref{sec6} for examples.
\begin{theorem}\label{Thm2}
In the setting of Theorem \ref{Thm1}, let \(\psi\) be an \(N\)-function satisfying the \(\Delta_2\cap\nabla_2\)-condition and \(p_{\psi^*}^{+}<d\). Then \(\mathcal I_{\psi,1}^{\infty}<\infty\) if and only if every solution of \eqref{eq.1main} satisfying
\[
|\mathbf B|\in L^\psi_{\mathrm{loc}}(\Omega,\mu),
\qquad
\mathbf V\in L^\gamma_{\mathrm{loc}}(\Omega,\mu),
\qquad
\nu\in L^\gamma_{\mathrm{loc}}(\Omega,dx),
\]
where \(\gamma:=[(\psi^*)_d]^*\), admits a locally bounded density \(\rho\). In this case,
\[
\rho\in H^{1,\psi}_{\mathrm{loc}}(\Omega)
\hookrightarrow C^{\varpi_\psi}_{\mathrm{loc}}(\Omega).
\]
\end{theorem}
The integral condition remains necessary even for nonnegative measures. However, the index condition \(p_{\psi^*}^{+}<d\) is not necessary for the regularity conclusion, as shown in Remark \ref{remk2}.

We also apply Theorem \ref{Thm2} to the study of \(L^r(\mu)\)-uniqueness of the Dirichlet operator
\[
\mathcal G_\rho
=\Delta+\frac{\nabla\rho}{\rho}\cdot\nabla,
\qquad
\mu=\rho\,dx,
\]
initially defined on \(C_c^\infty(\mathbb R^d)\). Bogachev, Krylov and Röckner \cite[Theorem 7]{bogachev1997elliptic}  established essential self-adjointness when \(\rho\) is locally uniformly positive, with \(\sqrt{\rho}\in H^{1,2}_{\mathrm{loc}}(\mathbb R^d)\) and \(|\nabla\rho/\rho|\in L^q_{\mathrm{loc}}(\mathbb R^d,\mu)\) for some \(q>d\). For \(d\geq3\), Lee \cite[Theorem 1.1]{lee2023strong} obtained \(L^r(\mu)\)-uniqueness for \(1<r\leq2\) under either of two assumptions: \(\rho\in H^{1,d}_{\mathrm{loc}}(\mathbb R^d)\) is locally bounded above and below by positive constants; or \(\rho\) is continuous, strictly positive, belongs to \(H^{1,2+\varepsilon}_{\mathrm{loc}}(\mathbb R^d)\) for some \(\varepsilon>0\), and has \(H^{1,d}_{\mathrm{loc}}\) regularity outside a ball. The case \(d=2\) is treated for continuous strictly positive \(\rho\in H^{1,p}_{\mathrm{loc}}(\mathbb R^2)\), \(p>2\); see Lee \cite[Remark 4.1(ii)]{lee2023strong}. Under the additional assumption of local uniform positivity, the regularity provided by Theorem \ref{Thm2} allows us to apply Lee's criteria. We provide an alternative proof based on the Fredholm alternative and the Lax–Milgram theorem. In Theorem \ref{L^r-uniq} we obtain in this way \(L^r(\mu)\)-uniqueness for \(1<r\leq2\) and \(d\geq2\), and consequently essential self-adjointness in \(L^2(\mu)\).

The paper is organized as follows. Section \ref{sec2} recalls basic properties of Orlicz spaces, Orlicz–Sobolev embeddings and the Mikhlin multiplier theorem. Section \ref{sec3} introduces Orlicz–Bessel potential spaces and establishes auxiliary regularity results. Section \ref{sec4} is devoted to the proofs of Theorems \ref{Thm1} and \ref{Thm2}, including the necessity of both integral conditions. Section \ref{sec5} establishes dissipativity and \(L^r(\mu)\)-uniqueness of Dirichlet operators. Section \ref{sec6}  provides examples illustrating Theorems \ref{Thm1} and \ref{Thm2}. Section \ref{sec7} is devoted to discussion and open questions.
\section{Preliminaries}\label{sec2}
We use the terminology and basic properties of Orlicz spaces and Orlicz–Sobolev embeddings from  \cite{cianchi1996continuity, cianchi1996sharp, cianchi2009some, harjulehto2019generalized}. Throughout, $d\ge2$ and $\Omega\subset \RR^d$ is open. We write \(U\Subset\Omega\) if \(U\) is open and \(\overline U\) is compact in \(\Omega\).

Let \(\Phi:[0,\infty)\to[0,\infty)\) be an \(N\)-function. Thus \(\Phi\) is convex and strictly increasing with \(\Phi(0)=0\) and
\[
\lim_{t\to0^+}\frac{\Phi(t)}{t}=0,
\qquad
\lim_{t\to\infty}\frac{\Phi(t)}{t}=\infty.
\]
Its complementary function \(\Phi^*\) and generalized inverse \(\Phi^{-1}\) are given respectively by
\[
\Phi^*(s):=\sup_{t\geq0}\{st-\Phi(t)\},
\qquad
\Phi^{-1}(s):=\inf\{t\geq0:\Phi(t)>s\},
\quad s\geq0.
\]
Since \(\Phi\) is continuous and strictly increasing, its generalized inverse coincides with the usual inverse function.

For two \(N\)-functions \(\Phi_1\) and \(\Phi_2\) we write \(\Phi_1\prec\Phi_2\) if there exists \(c>0\) such that
\[
\Phi_1(t)\leq\Phi_2(ct),
\qquad t\geq0.
\]
If both \(\Phi_1\prec\Phi_2\) and \(\Phi_2\prec\Phi_1\) hold, we write \(\Phi_1\asymp\Phi_2\). Recall that
\[
t\leq\Phi^{-1}(t)(\Phi^*)^{-1}(t)\leq2t,
\qquad t>0.
\]

We say that \(\Phi\) satisfies the \(\Delta_2\)-condition if there exists \(\ell>0\) such that
\[
\Phi(2t)\leq\ell\Phi(t),
\qquad t\geq0.
\]
The function \(\Phi\) satisfies the \(\nabla_2\)-condition if \(\Phi^*\) satisfies the \(\Delta_2\)-condition.

For \(p,q>0\), we write \(\Phi\in(\mathrm{aInc})_p\) and \(\Phi\in(\mathrm{aDec})_q\) if there exists \(L\geq1\) such that
\[
\frac{\Phi(s)}{s^p}
\leq L\frac{\Phi(t)}{t^p}, \qquad 
\frac{\Phi(t)}{t^q}
\leq L\frac{\Phi(s)}{s^q},
\qquad 0<s\leq t,
\]
respectively; see \cite[Definition~2.1.2, p.~14]{harjulehto2019generalized}.

For an \(N\)-function \(\Phi\) the condition \(\Phi\in\Delta_2\cap\nabla_2\) is equivalent to the existence of exponents
\[
1<p_0<p_\Phi^-\leq p_\Phi^+<p_1<\infty
\]
and a constant \(L\geq1\) such that
\[
L^{-1}\lambda^{p_0}\Phi(t)
\leq \Phi(\lambda t)
\leq L\lambda^{p_1}\Phi(t),
\qquad \lambda\geq1,\quad t>0.
\]
Equivalently,
\[
\Phi\in(\mathrm{aInc})_{p_0}
\cap(\mathrm{aDec})_{p_1};
\]
see, e.g., \cite{harjulehto2019generalized}. Here \(p_\Phi^-\) and \(p_\Phi^+\) denote the lower and upper Matuszewska–Orlicz indices of \(\Phi\). For $\Phi\in\Delta_2\cap \nabla_2$, the inverse comparison above gives
\[p_{\Phi^*}^+=\frac{p_\Phi^-}{p_\Phi^--1},\qquad p_{\Phi^*}^-=\frac{p_\Phi^+}{p_\Phi^+-1}.\]
Let \(\Phi\) be an \(N\)-function and let \(\mu\) be a positive Radon measure on \(\Omega\). For every \(\mu\)-measurable function \(u:\Omega\to\mathbb R\) the Luxemburg norm is defined by
\[
\|u\|_{L^\Phi(\Omega,\mu)}
:=\inf\left\{\lambda>0:
\int_\Omega\Phi\left(\frac{|u(x)|}{\lambda}\right)d\mu(x)\leq1
\right\}.
\]
The Orlicz–Hölder inequality gives
\[
\int_\Omega |fg|\,d\mu
\leq
2\|f\|_{L^\Phi(\Omega,\mu)}
\|g\|_{L^{\Phi^*}(\Omega,\mu)}
\]
for every \(f\in L^\Phi(\Omega,\mu)\) and \(g\in L^{\Phi^*}(\Omega,\mu)\); see \cite[Lemma~3.2.11, p.~58]{harjulehto2019generalized}.

The corresponding Orlicz space is given by
\[
L^\Phi(\Omega,\mu)
:=\left\{u:\Omega\to\mathbb R\ \mu\text{-measurable}:
\|u\|_{L^\Phi(\Omega,\mu)}<\infty\right\},
\]
where functions are identified \(\mu\)-almost everywhere.

If \(\Phi\in\Delta_2\), then
\[
u\in L^\Phi(\Omega,\mu)\quad\Longleftrightarrow\quad\int_\Omega\Phi(|u(x)|)\,d\mu(x)<\infty.
\]
If \(\Phi\in\Delta_2\cap\nabla_2\), then \(L^\Phi(\Omega,\mu)\) is a separable and reflexive Banach space. Its dual is isomorphic to \(L^{\Phi^*}(\Omega,\mu)\) with equivalent norms.

The corresponding local Orlicz space is defined by
\[
L^\Phi_{\mathrm{loc}}(\Omega,\mu)
:=\left\{u:\Omega\to\mathbb R\ \mu\text{-measurable}:
u|_U\in L^\Phi(U,\mu),\ \forall U\Subset\Omega\right\}.
\]
When \(\mu\) is Lebesgue measure we simply write \(L^\Phi(\Omega)\) and \(L^\Phi_{\mathrm{loc}}(\Omega)\).

Let \(m\geq1\) be an integer. The Orlicz–Sobolev space \(W^{m,\Phi}(\Omega)\) is defined by
\[
W^{m,\Phi}(\Omega)
:=\left\{
u\in L^\Phi(\Omega):
D^\alpha u\in L^\Phi(\Omega),\
\forall\alpha\in\mathbb N_0^d,\ |\alpha|\leq m
\right\},
\]
where \(\mathbb N_0=\{0,1,2,\ldots\}\) and, for each multi-index \(\alpha=(\alpha_1,\ldots,\alpha_d)\in\mathbb N_0^d\),
\[
|\alpha|:=\sum_{i=1}^d\alpha_i,\qquad D^\alpha u:=\frac{\partial^{|\alpha|}u}{\partial x_1^{\alpha_1}\cdots\partial x_d^{\alpha_d}}.
\]
The derivatives are understood in the distributional sense, with \(D^0u:=u\). The space \(W^{m,\Phi}(\Omega)\) is equipped with the norm
\[
\|u\|_{W^{m,\Phi}(\Omega)}
:=\sum_{|\alpha|\leq m}
\|D^\alpha u\|_{L^\Phi(\Omega)}.
\]
If \(\Phi\in\Delta_2\cap\nabla_2\), then \(W^{m,\Phi}(\Omega)\) is a separable and reflexive Banach space.

We define
\[
W_0^{m,\Phi}(\Omega)
:=\overline{C_c^\infty(\Omega)}^{\,W^{m,\Phi}(\Omega)},
\qquad
W^{-m,\Phi}(\Omega)
:=\bigl(W_0^{m,\Phi^*}(\Omega)\bigr)^*.
\]
Here \(C_c^\infty(\Omega)\) denotes the space of smooth functions with compact support in \(\Omega\).

The corresponding local Orlicz–Sobolev space is defined by
\[
W_{\mathrm{loc}}^{m,\Phi}(\Omega)
:=\left\{
u\in\mathcal D'(\Omega):
u|_U\in W^{m,\Phi}(U),\
\forall U\Subset\Omega
\right\}.
\]

Let \(\Phi\) be an \(N\)-function satisfying \(\Phi\in\Delta_2\cap\nabla_2\) and
\[
\mathcal I_{\Phi,1}^{0}
:=\int_0
\left(\frac{t}{\Phi(t)}\right)^{\frac{1}{d-1}}dt
<\infty.
\]
For $r\ge 0$, we set 
\[
H(r):=
\left(
\int_0^r
\left(\frac{t}{\Phi(t)}\right)^{\frac{1}{d-1}}dt
\right)^{\frac{d-1}{d}},
\qquad
\Phi_d:=\Phi\circ H^{-1},
\]
where \(H^{-1}\) denotes the generalized inverse of \(H\). For every bounded Lipschitz domain \(U\subset\mathbb R^d\) the space \(L^{\Phi_d}(U)\) is the optimal Orlicz target space for the continuous embedding
\[
W^{1,\Phi}(U)\hookrightarrow L^{\Phi_d}(U).
\]
The same embedding holds for \(U=\mathbb R^d\); see \cite{cianchi1999some}.
\begin{lemma}\label{lemma1}
Let $\Phi$ be an $N$-function satisfying $\Phi\in\Delta_2\cap \nabla_2$ and $p_\Phi^+<d$. Then $\mathcal I_{\Phi,1}^0<\infty$ and $\Phi_d$ is an $N$-function satisfying $\Phi_d\in \Delta_2\cap \nabla_2$. Moreover,
\[
\Phi_d^{-1}(t)\asymp t^{-1/d}\Phi^{-1}(t),\qquad t>0.
\]
\end{lemma}
\begin{proof}
Let $1<p_0<p_\Phi^-\le p_\Phi^+<p_1<d$. Then
$\Phi\in\mathrm{(aInc)}_{p_0}\cap\mathrm{(aDec)}_{p_1}$.
Since $\Phi$ is convex with $\Phi(0)=0$, we have,
for some $L\ge1$,
\[
\frac{r}{\Phi(r)}
\le \frac{s}{\Phi(s)}
\le L\frac{r^{p_1}}{\Phi(r)}s^{1-p_1},
\qquad 0<s\le r.
\]
In particular $\mathcal I_{\Phi,1}^0<\infty$,
and for every $r>0$ we have
\[
H(r)=
\left(\int_0^r
\left(\frac{s}{\Phi(s)}\right)^{\frac{1}{d-1}}ds
\right)^{\frac{d-1}{d}}
\asymp\frac{r}{\Phi(r)^{1/d}}.
\]
The integrand is positive and nonincreasing.
Hence $H$ is continuous, strictly increasing and concave.
Moreover, the $\mathrm{(aDec)}_{p_1}$-condition gives
$\Phi(r)\gtrsim r^{p_1}$ for $0<r\le1$ and
$\Phi(r)\lesssim r^{p_1}$ for $r\ge1$.
Since $p_1<d$,
\[
\lim_{r\to0^+}H(r)=0,
\qquad
\lim_{r\to\infty}H(r)=\infty.
\]
Thus $H$ is a bijection from $[0,\infty)$ onto itself.
Consequently,
\[
\Phi_d^{-1}(t)=H\big(\Phi^{-1}(t)\big)
\asymp t^{-1/d}\Phi^{-1}(t),
\qquad t>0.
\]
Since $H^{-1}$ is convex and strictly increasing,
so is $\Phi_d=\Phi\circ H^{-1}$, with $\Phi_d(0)=0$.
Moreover, the $\mathrm{(aInc)}_{p_0}$ and
$\mathrm{(aDec)}_{p_1}$-conditions give
\[
\lambda^{1/p_1}\Phi^{-1}(t)
\lesssim\Phi^{-1}(\lambda t)
\lesssim\lambda^{1/p_0}\Phi^{-1}(t),
\qquad \lambda\ge1,\ t>0.
\]
Set
\[
p_{0,d}:=\frac{dp_0}{d-p_0},
\qquad
p_{1,d}:=\frac{dp_1}{d-p_1}.
\]
By the preceding inverse estimate,
\[
\lambda^{1/p_{1,d}}\Phi_d^{-1}(t)
\lesssim\Phi_d^{-1}(\lambda t)
\lesssim\lambda^{1/p_{0,d}}\Phi_d^{-1}(t),
\qquad \lambda\ge1,\ t>0.
\]
Inverting these inequalities gives
$\Phi_d\in\mathrm{(aInc)}_{p_{0,d}}
\cap\mathrm{(aDec)}_{p_{1,d}}$.
Since $1<p_{0,d}<p_{1,d}<\infty$, we have
\[
\lim_{t\to0^+}\frac{\Phi_d(t)}{t}=0,
\qquad
\lim_{t\to\infty}\frac{\Phi_d(t)}{t}=\infty.
\]
Hence $\Phi_d$ is an $N$-function satisfying
$\Phi_d\in\Delta_2\cap\nabla_2$.
\end{proof}
For the continuity embedding, assume that
\[
\mathcal I_{\Phi,1}^{\infty}
:=\int^\infty
\left(\frac{t}{\Phi(t)}\right)^{\frac1{d-1}}dt
<\infty.
\]
For \(t,r>0\), define
\[
\Theta_\Phi(t)
:=\frac{d}{d-1}\,t^{\frac d{d-1}}
\int_t^\infty
\frac{\Phi^*(s)}{s^{1+\frac d{d-1}}} \,ds,
\qquad
\varpi_\Phi(r)
:=\frac{r^{1-d}}{\Theta_\Phi^{-1}(r^{-d})}.
\]
By \cite[Theorem 3, pp. 585–586]{cianchi1996continuity}, the continuous embedding
\[
W^{1,\Phi}(U)\hookrightarrow C^{\varpi_\Phi}(\overline U)
\]
holds for every bounded Lipschitz domain \(U\subset\mathbb R^d\). Here \(C^{\varpi_\Phi}(\overline U)\) denotes the space of continuous functions on \(\overline U\) for which the following norm is finite
\[
\|u\|_{C^{\varpi_\Phi}(\overline U)}
:=
\|u\|_{C(\overline U)}
+
\sup_{\substack{x,y\in\overline U\\x\neq y}}
\frac{|u(x)-u(y)|}{\varpi_\Phi(|x-y|)}.
\]
We denote by \(\mathbf{k}_d\) the fundamental solution of the Laplacian in \(\mathbb{R}^d\), with \(\Delta\mathbf{k}_d=\delta_0\), where \(\delta_0\) is the Dirac measure at the origin. For \(x\neq 0\),
\[
\begin{aligned}
\mathbf{k}_d(x)&=
\begin{cases}
\displaystyle\frac{1}{2\pi}\log|x|,
& d=2,\\[6pt]
\displaystyle\frac{1}{(2-d)|\mathbb{S}^{d-1}|}|x|^{2-d},
& d\geq 3,
\end{cases}
\qquad
|\nabla\mathbf{k}_d(x)|=c_d|x|^{1-d},
\qquad
c_d=\frac{1}{|\mathbb{S}^{d-1}|}.
\end{aligned}
\]
\begin{lemma}\label{lemma20}
 Let \(\psi\) be an \(N\)-function satisfying \(\psi\in\Delta_2\cap\nabla_2\). For every \(R>0\),
\[
\mathcal{I}_{\psi,1}^{\infty}<\infty
\quad\Longleftrightarrow\quad
|\nabla\mathbf{k}_d|\in L^{\psi^*}(B_R).
\]
\end{lemma}
\begin{proof}
Set \(d_c=d/(d-1)\) and \(s_0=c_dR^{1-d}\). Using polar coordinates and the change of variable \(s=c_dr^{1-d}\), we obtain
\[
\int_{B_R}\psi^*(|\nabla\mathbf k_d(x)|)\,dx
=\frac{c_d^{d_c-1}}{d-1}
\int_{s_0}^{\infty}\frac{\psi^*(s)}{s^{d_c+1}}\,ds.
\]
Since \(\psi^*\in\Delta_2\), the left-hand side is finite if and only if \(|\nabla\mathbf k_d|\in L^{\psi^*}(B_R)\).

Let \(v(t):=\psi'_+(t)\) denote the right derivative of \(\psi\). By convexity, \(v\) is nondecreasing and \(\psi(t)=\int_0^t v(\tau)\,d\tau\). The monotonicity of \(v\) and the \(\Delta_2\)-condition yield
\[
\frac{\psi(t)}{t}\leq v(t)
\leq\frac{\psi(2t)-\psi(t)}{t}
\lesssim\frac{\psi(t)}{t},
\qquad t>0.
\]
In particular, \(v(t)\to\infty\) as \(t\to\infty\). Since \(t\mapsto s-v(t)\) is nonincreasing and eventually negative, we have
\[
\psi^*(s)
=\sup_{r\geq0}\int_0^r(s-v(t))\,dt
=\int_0^\infty(s-v(t))_+\,dt,
\]
where \(a_+:=\max\{a,0\}\). Let \(T\geq1\) satisfy \(v(t)\geq s_0\) for \(t\geq T\). By Tonelli's theorem and since \((s-v(t))_+=0\) for \(s\leq v(t)\), we obtain
\[
\begin{aligned}
\int_{s_0}^\infty\frac{\psi^*(s)}{s^{d_c+1}}\,ds
&=\underbrace{\int_0^T\int_{s_0}^\infty
\frac{(s-v(t))_+}{s^{d_c+1}}\,ds\,dt}_{\mathrm{J}_0}+\int_T^\infty\int_{v(t)}^\infty
\frac{s-v(t)}{s^{d_c+1}}\,ds\,dt\\
&=\mathrm{J}_0+\frac1{d_c(d_c-1)}
\int_T^\infty v(t)^{1-d_c}\,dt.
\end{aligned}
\]
Since \(0\leq(s-v(t))_+\leq s\), we have \(0\leq \mathrm{J}_0\leq Ts_0^{1-d_c}/(d_c-1)<\infty\). Moreover, \(v(t)\asymp\psi(t)/t\) and \(d_c-1=1/(d-1)\). Thus the last integral is finite if and only if \(\mathcal I_{\psi,1}^{\infty}<\infty\).
\end{proof}
As the Mikhlin multiplier theorem is needed to study Bessel potentials in Orlicz spaces, we collect below the results that will be used in the sequel; see \cite{bonino2024fourier}.
\begin{deft} 
A function \(m\in C^{\lfloor d/2\rfloor+1}(\mathbb R^d\setminus\{0\})\) is said to satisfy the Mikhlin multiplier condition if
\[
\sup_{\xi\neq0}\left(|\xi|^{|\alpha|}|D^\alpha m(\xi)|\right)<\infty
\]
for every \(\alpha\in\mathbb N_0^d\) with \(|\alpha|\leq\lfloor d/2\rfloor+1\).
\end{deft}
\begin{exams}\label{Exams.Mikhlin}
\begin{enumerate}
 \item Let $s\in\mathbb R$ and $m_s(\xi):=(1+|\xi|^2)^{s/2}$. By
\cite[Example~6.4, p.~33]{wong2014introduction}, for every $\alpha\in\mathbb N_0^d$
there exists $C_{s,\alpha}>0$ such that
\[
|D^\alpha m_s(\xi)|\le C_{s,\alpha}(1+|\xi|)^{s-|\alpha|},\qquad \xi\in\mathbb R^d.
\]
If $s\le0$, then, since $|\xi|\le 1+|\xi|$,
\[
|\xi|^{|\alpha|}|D^\alpha m_s(\xi)|
\le C_{s,\alpha}\Big(\frac{|\xi|}{1+|\xi|}\Big)^{|\alpha|}(1+|\xi|)^{s}
\le C_{s,\alpha}(1+|\xi|)^{s}\le C_{s,\alpha}.
\]
Conversely, the Mikhlin multiplier condition with $\alpha=0$ implies that $m_s$ is
bounded; since $m_s(\xi)\sim|\xi|^s$ as $|\xi|\to\infty$, this forces $s\le0$.
Therefore $m_s$ satisfies the Mikhlin multiplier condition if and only if $s\le0$.
\item Let $k\ge1$ be an integer and $\alpha\in\mathbb N_0^d$ with $|\alpha|\le k$. The symbol
\[
m_{\alpha,k}(\xi):=\frac{(i\xi)^\alpha}{(1+|\xi|^2)^{k/2}},\qquad \xi\in\mathbb R^d,
\]
satisfies the Mikhlin multiplier condition; see  \cite[Theorem~3, p.~36]{salo2008function}.
\item Let \(\eta\in C^\infty(\mathbb R^d)\) satisfy \(\eta=0\) on \(B_1\) and \(\eta=1\) outside \(B_2\). Define
\[
m_\eta(\xi):=-\frac{1+|\xi|^2}{|\xi|^2}\eta(\xi)
=-(1+|\xi|^{-2})\eta(\xi),
\qquad \xi\neq0.
\]
Since \(|\xi|^{-2}\) is smooth on \(\mathbb R^d\setminus\{0\}\) and \(\eta\) vanishes on \(B_1\), \(m_\eta\) is smooth on \(\mathbb R^d\setminus\{0\}\) and vanishes on \(B_1\setminus\{0\}\). Extending by zero at the origin gives \(m_\eta\in C^\infty(\mathbb R^d)\). For \(|\xi|\geq2\), we have \(\eta=1\), so \(m_\eta(\xi)=-1-|\xi|^{-2}\). For \(\alpha=0\), \(|m_\eta|\leq5/4\). For \(|\alpha|\geq1\), \(D^\alpha m_\eta=-D^\alpha(|\xi|^{-2})\). The function \(|\xi|^{-2}\) is smooth on \(\mathbb R^d\setminus\{0\}\) and homogeneous of degree \(-2\), so \(D^\alpha(|\xi|^{-2})\) is homogeneous of degree \(-2-|\alpha|\), and therefore
\[
|D^\alpha m_\eta(\xi)|\leq C_\alpha|\xi|^{-2-|\alpha|},
\qquad C_\alpha:=\max_{|\omega|=1}|D^\alpha(|\cdot|^{-2})(\omega)|.
\]
Hence \(|\xi|^{|\alpha|}|D^\alpha m_\eta(\xi)|\leq C_\alpha|\xi|^{-2}\leq C_\alpha\) for \(|\xi|\geq2\). For \(|\xi|\leq2\), \(D^\alpha m_\eta\) is continuous on \(\mathbb R^d\), hence bounded on the compact set \(\{|\xi|\leq2\}\) by some \(M_\alpha\). Then \(|\xi|^{|\alpha|}|D^\alpha m_\eta(\xi)|\leq2^{|\alpha|}M_\alpha\). Combining both estimates, we obtain
\[
\sup_{\xi\neq0}|\xi|^{|\alpha|}|D^\alpha m_\eta(\xi)|<\infty
\qquad\text{for every }\alpha\in\mathbb N_0^d.
\]
Thus \(m_\eta\) satisfies the Mikhlin multiplier condition.
\end{enumerate}
\end{exams}
We denote by \(\mathcal S(\mathbb R^d)\) the Schwartz space and by \(\mathcal S'(\mathbb R^d)\) its dual, the space of tempered distributions. We denote by \(\mathcal F\) the Fourier transform and by \(\mathcal F^{-1}\) its inverse. We write \(\widehat f:=\mathcal Ff\).
\begin{theo}\label{pr.thm.1}
Let \(\Phi\) be an N-function satisfying \(\Phi\in\Delta_2\cap\nabla_2\). Let \(m\) satisfy the Mikhlin multiplier condition. Then the Fourier multiplier
\[
m(D)f:=\mathcal F^{-1}(m\widehat f),
\]
initially defined on \(\mathcal S(\mathbb R^d)\), extends to a bounded linear operator on \(L^\Phi(\mathbb R^d)\). In particular,
\[
\|m(D)f\|_{L^\Phi(\mathbb R^d)}
\lesssim\|f\|_{L^\Phi(\mathbb R^d)},
\qquad f\in L^\Phi(\mathbb R^d).
\]
\end{theo}
\begin{proof}
Since \(\Phi\in\Delta_2\cap\nabla_2\), it is a strict Young function in the sense of \cite[Definition 1.7]{bonino2024fourier}. The result follows from \cite[Theorem 0.1]{bonino2024fourier}.
\end{proof}
\section{Orlicz–Bessel Potential Spaces}\label{sec3}
Let \(s\in\mathbb R\) and let \(A\) be a Young function. By Example \ref{Exams.Mikhlin}(1), the symbol \(m_s(\xi)=(1+|\xi|^2)^{s/2}\) and all its derivatives have at most polynomial growth. Hence multiplication by \(m_s\) is continuous on \(\mathcal S(\mathbb R^d)\). By duality, the operator
\[
(I-\Delta)^{s/2}u
:=\mathcal F^{-1}\left((1+|\xi|^2)^{s/2}\widehat u\right)
\]
is well defined on \(\mathcal S'(\mathbb R^d)\). Moreover, by \cite[Remark 1.11, Eq. (1.11)]{bonino2024fourier},
\[
L^A(\mathbb R^d)
\hookrightarrow L^1(\mathbb R^d)+L^\infty(\mathbb R^d)
\hookrightarrow\mathcal S'(\mathbb R^d).
\]
The Orlicz–Bessel potential space is defined by
\[
H^{s,A}(\mathbb R^d):=
\left\{
u\in\mathcal S'(\mathbb R^d):
(I-\Delta)^{s/2}u\in L^A(\mathbb R^d)
\right\}.
\]
It is a Banach space equipped with the norm
\[
\|u\|_{H^{s,A}(\mathbb R^d)}
:=\|(I-\Delta)^{s/2}u\|_{L^A(\mathbb R^d)}.
\]
For \(u\in\mathcal D'(\Omega)\) and \(\zeta\in C_c^\infty(\Omega)\), the product \(\zeta u\) has compact support in \(\Omega\). Its extension by zero belongs to \(\mathcal S'(\mathbb R^d)\) and is still denoted by \(\zeta u\). We define
\[
H_{\mathrm{loc}}^{s,A}(\Omega):=
\left\{
u\in\mathcal D'(\Omega):
\zeta u\in H^{s,A}(\mathbb R^d),
\ \forall\zeta\in C_c^\infty(\Omega)
\right\}.
\]
In what follows we assume that \(A=\Phi\) is an N-function satisfying \(\Phi\in\Delta_2\cap\nabla_2\). For \(s=0\), we have \(H^{0,\Phi}(\mathbb R^d)=L^\Phi(\mathbb R^d)\). For \(s>0\), applying Example \ref{Exams.Mikhlin}(1) and Theorem \ref{pr.thm.1} to the symbol \(m_{-s}\) yields
\[
H^{s,\Phi}(\mathbb R^d)\hookrightarrow L^\Phi(\mathbb R^d).
\]
For \(s<0\), the elements of \(H^{s,\Phi}(\mathbb R^d)\) need not be represented by locally integrable functions.

For positive integer orders, we have
\[
H^{m,\Phi}(\mathbb R^d)=W^{m,\Phi}(\mathbb R^d),
\qquad m\in\mathbb N^*,
\]
with equivalent norms; see \cite[Theorems~3.4–3.5 and Remark~3.6, pp.~7–10]{ochoa2026function}. For negative integer orders on an open set \(U\subseteq\mathbb R^d\), we use the duality convention
\[
H^{-m,\Phi}(U):=
\left(W_0^{m,\Phi^*}(U)\right)^*,
\qquad m\in\mathbb N^*.
\]
\begin{lemma}\label{lemma2}
    Let \(\Phi\) be an \(N\)-function satisfying \(\Phi\in\Delta_2\cap\nabla_2\) and \(p^+_\Phi<d\). Then
\[
L_{\mathrm{loc}}^\Phi(\Omega)
\hookrightarrow H_{\mathrm{loc}}^{-1,\Phi_d}(\Omega).
\]
\end{lemma}
\begin{proof} 
By Lemma \ref{lemma1}, we have \(\mathcal I_{\Phi,1}^0<\infty\) and \(\Phi_d\in\Delta_2\cap\nabla_2\). The global Orlicz–Sobolev embedding yields
\[
H^{1,\Phi}(\mathbb R^d)
=W^{1,\Phi}(\mathbb R^d)
\hookrightarrow L^{\Phi_d}(\mathbb R^d).
\]
Let \(f\in L_{\mathrm{loc}}^\Phi(\Omega)\) and \(\zeta\in C_c^\infty(\Omega)\). Since \(\zeta f\in L^\Phi(\mathbb R^d)\), we have
\[
(I-\Delta)^{-1/2}(\zeta f)
\in H^{1,\Phi}(\mathbb R^d).
\]
By the above embedding,
\[
\|\zeta f\|_{H^{-1,\Phi_d}(\mathbb R^d)}
=\|(I-\Delta)^{-1/2}(\zeta f)\|_{L^{\Phi_d}(\mathbb R^d)}\lesssim\|(I-\Delta)^{-1/2}(\zeta f)\|_{H^{1,\Phi}(\mathbb R^d)}=\|\zeta f\|_{L^\Phi(\mathbb R^d)}.
\]
Since \(\zeta\) is arbitrary, the desired embedding follows.
\end{proof}
\begin{lemma}\label{lemma3}
Let \(s\in\mathbb R\) and \(\Phi\) be an \(N\)-function satisfying \(\Phi\in\Delta_2\cap\nabla_2\), and let \(u\in\mathcal D'(\Omega)\). Then the following assertions hold:
\begin{enumerate}
    \item[(i)] If \(\Delta u\in H_{\mathrm{loc}}^{s,\Phi}(\Omega)\), then \(u\in H_{\mathrm{loc}}^{s+2,\Phi}(\Omega)\).
   \item[(ii)] If \(u\in H_{\mathrm{loc}}^{s,\Phi}(\Omega)\), then \(\partial_i u\in H_{\mathrm{loc}}^{s-1,\Phi}(\Omega)\), \(i=1,\ldots,d\). 
\end{enumerate}
\end{lemma}
\begin{proof}
To prove (i), let \(\chi\in C_c^\infty(\Omega)\). Since \(\operatorname{supp}\chi\Subset\Omega\), there exist an open set \(V\Subset\Omega\) and \(\zeta\in C_c^\infty(\Omega)\) such that
\[
\operatorname{supp}\chi\subset V,
\qquad \zeta=1\text{ on }V.
\]
Set \(f:=\zeta\Delta u\in H^{s,\Phi}(\mathbb R^d)\). Then \(\operatorname{supp}f\subseteq\operatorname{supp}\zeta\Subset\Omega\) and \(f=\Delta u\) in \(\mathcal D'(V)\). Moreover, \(f\in\mathcal S'(\mathbb R^d)\) and hence \(\widehat f\in\mathcal S'(\mathbb R^d)\). Let \(\eta\in C^\infty(\mathbb R^d)\) be such that \(\eta=0\) for \(|\xi|\leq1\) and \(\eta=1\) for \(|\xi|\geq2\). The symbol
\[
a(\xi):=-\frac{\eta(\xi)}{|\xi|^2},
\qquad \xi\neq0,
\]
extends smoothly by zero at the origin and has bounded derivatives of all orders. Thus \(a\widehat f\in\mathcal S'(\mathbb R^d)\), and
\[
v:=\mathcal F^{-1}(a\widehat f)
\in\mathcal S'(\mathbb R^d).
\]
By definition,
\[
(I-\Delta)^{(s+2)/2}v
=m_\eta(D)(I-\Delta)^{s/2}f, \qquad 
m_\eta(\xi):=-\frac{(1+|\xi|^2)\eta(\xi)}{|\xi|^2},
\qquad \xi\neq0.
\]
By Example \ref{Exams.Mikhlin}(3), \(m_\eta\) satisfies the Mikhlin multiplier condition. Hence Theorem \ref{pr.thm.1} yields
\[
\|v\|_{H^{s+2,\Phi}(\mathbb R^d)}=\|m_\eta(D)(I-\Delta)^{s/2}f\|_{L^\Phi(\mathbb R^d)}\lesssim\|(I-\Delta)^{s/2}f\|_{L^\Phi(\mathbb R^d)}=\|f\|_{H^{s,\Phi}(\mathbb R^d)}.
\]
Consequently \(v\in H^{s+2,\Phi}(\mathbb R^d)\). Since \(\chi\in C_c^\infty(\mathbb R^d)\), the symbol \(q(x,\xi):=\chi(x)\) belongs to \(S^{0,0}(\mathbb R^{2d})\) and satisfies \(\operatorname{Op}(q)v=\chi v\). Applying \cite[Theorem 3.8(1), p.~19]{bonino2024fourier} with \(m=\mu=0\) and using the identification \(H_{0,s+2}^\Phi(\mathbb R^d)=H^{s+2,\Phi}(\mathbb R^d)\), we obtain
\[
\|\chi v\|_{H^{s+2,\Phi}(\mathbb R^d)}
\lesssim\|v\|_{H^{s+2,\Phi}(\mathbb R^d)}.
\]
Moreover,
\[
\Delta v
=\mathcal F^{-1}(\eta\widehat f)=f-\mathcal F^{-1}\big((1-\eta)\widehat f\big)=f-k*f,
\]
where \(k:=\mathcal F^{-1}(1-\eta)\in\mathcal S(\mathbb R^d)\), since \(1-\eta\in C_c^\infty(\mathbb R^d)\). As \(f\) is compactly supported, we have \(k*f\in C^\infty(\mathbb R^d)\). Since \(f=\Delta u\) in \(V\), it follows that 
$\Delta(u-v)=k*f\in C^\infty(V).$ By the hypoellipticity of the Laplacian, \(u-v\in C^\infty(V)\). Since \(\operatorname{supp}\chi\Subset V\), we have
\[
\chi(u-v)\in C_c^\infty(\mathbb R^d)
\subseteq H^{s+2,\Phi}(\mathbb R^d).
\]
Consequently
\[
\chi u=\chi v+\chi(u-v)
\in H^{s+2,\Phi}(\mathbb R^d).
\]
Since \(\chi\in C_c^\infty(\Omega)\) is arbitrary, we conclude that
\[
u\in H_{\mathrm{loc}}^{s+2,\Phi}(\Omega).
\]
To prove (ii), let \(\zeta\in C_c^\infty(\Omega)\) and \(i\in\{1,\ldots,d\}\). By the Leibniz rule in the distributional sense,
\[
\zeta\partial_i u=\partial_i(\zeta u)-(\partial_i\zeta)u.
\]
Since \(\zeta,\partial_i\zeta\in C_c^\infty(\Omega)\), we have \(\zeta u,(\partial_i\zeta)u\in H^{s,\Phi}(\mathbb R^d)\). Moreover,
\[
(I-\Delta)^{(s-1)/2}\partial_i(\zeta u)
=m_i(D)(I-\Delta)^{s/2}(\zeta u),
\]
where \(m_i(\xi):=i\xi_i(1+|\xi|^2)^{-1/2}\). By Example \ref{Exams.Mikhlin}(2), with \(k=1\) and \(\alpha=e_i\), where \(e_i\) denotes the \(i\)-th canonical basis vector of \(\mathbb R^d\), and by Theorem \ref{pr.thm.1},
\[
\|\partial_i(\zeta u)\|_{H^{s-1,\Phi}(\mathbb R^d)}
\lesssim\|\zeta u\|_{H^{s,\Phi}(\mathbb R^d)}.
\]
Similarly,
\[
(I-\Delta)^{(s-1)/2}((\partial_i\zeta)u)
=m_{-1}(D)(I-\Delta)^{s/2}((\partial_i\zeta)u),
\]
where \(m_{-1}(\xi)=(1+|\xi|^2)^{-1/2}\). By Example \ref{Exams.Mikhlin}(1) and Theorem \ref{pr.thm.1},
\[
\|(\partial_i\zeta)u\|_{H^{s-1,\Phi}(\mathbb R^d)}
\lesssim\|(\partial_i\zeta)u\|_{H^{s,\Phi}(\mathbb R^d)}.
\]
Consequently \(\zeta\partial_i u\in H^{s-1,\Phi}(\mathbb R^d)\). Since \(\zeta\) is arbitrary, we conclude that
\[
\partial_i u\in H_{\mathrm{loc}}^{s-1,\Phi}(\Omega),
\qquad i=1,\ldots,d.
\]
\end{proof} 
\section{Proofs of Theorems \ref{Thm1} and \ref{Thm2}}\label{sec4}
The following lemma will be needed in the proof below.
\begin{lemma}\label{lemma4}
Let \(\Omega\subseteq\mathbb R^d\) be a nonempty open set and let \(\Phi\) be an N-function satisfying \(\Phi\in\Delta_2\cap\nabla_2\). Then the following assertions are equivalent:
\begin{enumerate}
    \item[(i)] \(\mathcal I_{\Phi^*,1}^{\infty}<\infty\).
\item[(ii)] Every signed Radon measure \(\nu\) on \(\Omega\) belongs to \(H_{\mathrm{loc}}^{-1,\Phi}(\Omega)\).
\end{enumerate}
\end{lemma}
\begin{proof}
(i) \(\Rightarrow\) (ii). Let \(\zeta\in C_c^\infty(\Omega)\) and let \(R>0\) be such that \(\operatorname{supp}\zeta\subset B_R\). The finite signed measure \(\zeta\nu\), extended by zero to \(\mathbb R^d\), belongs to \(\mathcal S'(\mathbb R^d)\). Since the symbol \(m_{-1}(\xi)=(1+|\xi|^2)^{-1/2}\) is even, for every \(\varphi\in C_c^\infty(\mathbb R^d)\), we have
\[
\begin{aligned}
\Big|\langle(I-\Delta)^{-1/2}(\zeta\nu),\varphi\rangle\Big|
&=\Big|\langle\zeta\nu,(I-\Delta)^{-1/2}\varphi\rangle\Big|\\
&=\left|\int_\Omega\zeta(I-\Delta)^{-1/2}\varphi\,d\nu\right|\\
&\leq\|\zeta\|_{L^\infty(\Omega)}
|\nu|(\operatorname{supp}\zeta)
\|(I-\Delta)^{-1/2}\varphi\|_{L^\infty(B_R)}.
\end{aligned}
\]
Since \(\Phi^*\in\Delta_2\cap\nabla_2\) and \(\mathcal I_{\Phi^*,1}^{\infty}<\infty\), the Orlicz–Morrey embedding yields
\[
H^{1,\Phi^*}(\mathbb R^d)
=W^{1,\Phi^*}(\mathbb R^d)
\hookrightarrow L^\infty(B_R).
\]
Consequently
\[
\begin{aligned}
|\langle(I-\Delta)^{-1/2}(\zeta\nu),\varphi\rangle|
&\lesssim\|\zeta\|_{L^\infty(\Omega)}
|\nu|(\operatorname{supp}\zeta)
\|(I-\Delta)^{-1/2}\varphi\|_{H^{1,\Phi^*}(\mathbb R^d)}\\
&=\|\zeta\|_{L^\infty(\Omega)}
|\nu|(\operatorname{supp}\zeta)
\|\varphi\|_{L^{\Phi^*}(\mathbb R^d)}.
\end{aligned}
\]
By density of \(C_c^\infty(\mathbb R^d)\) in \(L^{\Phi^*}(\mathbb R^d)\) and Orlicz duality, we obtain \((I-\Delta)^{-1/2}(\zeta\nu)\in L^\Phi(\mathbb R^d)\). Hence \(\zeta\nu\in H^{-1,\Phi}(\mathbb R^d)\). Since \(\zeta\) is arbitrary, the result follows.

(ii) \(\Rightarrow\) (i). Let \(x_0\in\Omega\) and \(\zeta\in C_c^\infty(\Omega)\) with \(\zeta=1\) near \(x_0\). By assumption, \(\zeta\delta_{x_0}=\delta_{x_0}\in H^{-1,\Phi}(\mathbb R^d)\). By the evenness of \(m_{-1}\) and the Orlicz–Hölder inequality,
\[
\begin{aligned}
|\varphi(x_0)|
=\left|\left\langle
(I-\Delta)^{-1/2}\delta_{x_0},
(I-\Delta)^{1/2}\varphi
\right\rangle\right|
&\leq 2\|\delta_{x_0}\|_{H^{-1,\Phi}(\mathbb R^d)}
\|\varphi\|_{H^{1,\Phi^*}(\mathbb R^d)}\\
&\leq C\|\varphi\|_{W^{1,\Phi^*}(\mathbb R^d)},
\end{aligned}
\]
where \(C>0\) is independent of \(\varphi\in C_c^\infty(\mathbb R^d)\). For \(x\in\mathbb R^d\), set \(\varphi_x:=\varphi(\cdot+x-x_0)\). By the preceding estimate and translation invariance,
\[
|\varphi(x)|=|\varphi_x(x_0)|
\leq C\|\varphi_x\|_{W^{1,\Phi^*}(\mathbb R^d)}
=C\|\varphi\|_{W^{1,\Phi^*}(\mathbb R^d)}.
\]
Since \(C\) is independent of \(x\), taking the supremum yields \(\|\varphi\|_{L^\infty(\mathbb R^d)}\leq C\|\varphi\|_{W^{1,\Phi^*}(\mathbb R^d)}\). By zero extension and the Poincaré inequality, for every \(u\in C_c^\infty(B_R)\),
\[
\|u\|_{L^\infty(B_R)}
\leq C\|u\|_{W^{1,\Phi^*}(B_R)}
\leq C_R\|\nabla u\|_{L^{\Phi^*}(B_R)}.
\]
By density, this estimate extends to \(W_0^{1,\Phi^*}(B_R)\). Hence \cite[Theorem~1a, p.~577]{cianchi1996continuity} yields 
\[
\int_1^\infty\frac{\Phi(t)}{t^{1+\frac{d}{d-1}}}\,dt<\infty.
\]
By polar coordinates, \(|\nabla\mathbf{k}_d|\in L^\Phi(B_R)\). Lemma \ref{lemma20}, applied with \(\psi=\Phi^*\), yields \(\mathcal I_{\Phi^*,1}^{\infty}<\infty\). 
\end{proof}
\begin{proof}[Proof of Theorem~\ref{Thm1}]
\textit{(i)\(\Rightarrow\)(ii).} Since \(|\mathbf B|,\mathbf V\in L_{\mathrm{loc}}^1(\Omega,\mu)\), the measures \(\mathbf B^i\mu\) and \(\mathbf V\mu\) are signed Radon measures on \(\Omega\). Under the condition \(\mathcal I_{\Phi^*,1}^{\infty}<\infty\), Lemma \ref{lemma4} yields
\[
\mathbf B^i\mu,\ \mathbf V\mu,\ \nu
\in H_{\mathrm{loc}}^{-1,\Phi}(\Omega),
\qquad i=1,\ldots,d.
\]
By Lemma \ref{lemma3}(ii),
\[
\partial_i(\mathbf B^i\mu)
\in H_{\mathrm{loc}}^{-2,\Phi}(\Omega),
\qquad i=1,\ldots,d.
\]
Since \(H_{\mathrm{loc}}^{-1,\Phi}(\Omega)\hookrightarrow H_{\mathrm{loc}}^{-2,\Phi}(\Omega)\), it follows from \eqref{eq:BB} that
\[
\Delta\mu\in H_{\mathrm{loc}}^{-2,\Phi}(\Omega).
\]
Hence, by Lemma \ref{lemma3}(i),
\[
\mu\in L_{\mathrm{loc}}^\Phi(\Omega).
\]
Therefore \(\mu\) admits a density \(\rho\in L_{\mathrm{loc}}^\Phi(\Omega)\).

\textit{(ii)\(\Rightarrow\)(i).} By translation, assume that \(0\in\Omega\) and fix \(R>0\) such that \(B_R\Subset\Omega\). By Lemma \ref{lemma20}, it suffices to prove that \(|\nabla\mathbf k_d|\in L^\Phi(B_R)\). Fix \(i\in\{1,\ldots,d\}\). For every real-valued \(f\in L^1(B_{R/2})\), extended by zero to \(\mathbb R^d\), set \(Tf:=\partial_i\mathbf k_d*f\). Since \(|\partial_i\mathbf k_d(x)|\leq c_d|x|^{1-d}\), we have \(\partial_i\mathbf k_d\in L^1_{\mathrm{loc}}(\mathbb R^d)\). For every \(r>0\), the identity
\[
Tf=(\mathbf 1_{B_{r+R/2}}\partial_i\mathbf k_d)*f
\quad\text{a.e. in }B_r
\]
and Young's inequality yield
\[
\|Tf\|_{L^1(B_r)}
\leq
\|\partial_i\mathbf k_d\|_{L^1(B_{r+R/2})}
\|f\|_{L^1(B_{R/2})}.
\]
Thus \(Tf\in L^1_{\mathrm{loc}}(\mathbb R^d)\). By \(\sigma\)-finiteness of Lebesgue measure, at most countably many level sets of \(Tf\) have positive measure. Hence there exists \(c\in\mathbb R\) such that \(Tf+c\neq0\) almost everywhere in \(\Omega\). Set
\[
\rho:=Tf+c,\quad
\mu:=\rho\,dx,\quad
\mathbf B:=\frac{f}{\rho}e_i,\quad
\mathbf V=\nu=0,
\]
where \(e_i\) is the \(i\)-th canonical basis vector and \(\mathbf B=0\) on \(\{\rho=0\}\). Since \(\rho\in L^1_{\mathrm{loc}}(\Omega)\), \(\mu\) is a signed Radon measure. Moreover, \(\mathbf B\rho=fe_i\) almost everywhere and
\[
\int_\Omega|\mathbf B|\,d|\mu|
=\int_\Omega|f|\,dx
=\|f\|_{L^1(B_{R/2})}<\infty.
\]
Using \(\Delta\mathbf k_d=\delta_0\) and the compact support of \(f\), we obtain in \(\mathcal D'(\Omega)\)
\[
\mathcal L^*\mu
=\Delta(Tf)-\operatorname{div}(fe_i)=\partial_i(\Delta\mathbf k_d)*f-\partial_i f=0.
\]
By (ii), \(\rho\in L^\Phi_{\mathrm{loc}}(\Omega)\), hence \(Tf=\rho-c\in L^\Phi(B_R)\). The graph of \(T:L^1(B_{R/2})\to L^\Phi(B_R)\) is the kernel of the continuous map
\[
\begin{aligned}
L^1(B_{R/2})\times L^\Phi(B_R)
&\longrightarrow L^1(B_R),\\
(f,g)&\longmapsto Tf-g.
\end{aligned}
\]
Indeed, continuity follows from Young's estimate above and the embedding \(L^\Phi(B_R)\hookrightarrow L^1(B_R)\). By the closed graph theorem \cite[Theorem~2.9, p.~37]{brezis2011functional}, we obtain
\[
\|Tf\|_{L^\Phi(B_R)}
\leq C\|f\|_{L^1(B_{R/2})},
\]
with \(C>0\) independent of \(f\). Taking \(f=\eta_\varepsilon\), where \(\eta_\varepsilon\) is a standard mollifier with \(0<\varepsilon<R/2\), yields
\[
\|\partial_i\mathbf k_d*\eta_\varepsilon\|_{L^\Phi(B_R)}
\leq C.
\]
Since \(\partial_i\mathbf k_d\) is continuous outside the origin, Fatou's lemma gives
\[
\int_{B_R}\Phi\left(\frac{|\partial_i\mathbf k_d|}{C}\right)dx
\leq
\liminf_{\varepsilon\to0^+}
\int_{B_R}\Phi\left(
\frac{|\partial_i\mathbf k_d*\eta_\varepsilon|}{C}
\right)dx
\leq1.
\]
Thus \(\partial_i\mathbf k_d\in L^\Phi(B_R)\). Since \(i\) is arbitrary and \(|\nabla\mathbf k_d|\leq\sum_{i=1}^d|\partial_i\mathbf k_d|\), we obtain \(|\nabla\mathbf k_d|\in L^\Phi(B_R)\). 
\end{proof}
\begin{remk}\label{remk1}
\begin{enumerate}
\item For nonnegative measures \(\mu\) satisfying \eqref{eq.1main} with \(|\mathbf B|,\mathbf V\in L^1_{\mathrm{loc}}(\Omega,\mu)\), \cite[Corollary 3.2(i), p. 942]{bogachev2025regularity} yields \(\rho\in L^{d_c}_{\mathrm{loc}}(\Omega)\), whereas \(\mathcal I_{\Phi^*,1}^{\infty}=\infty\) for \(\Phi(t)=t^{d_c}\).
\item The space \(L^{d_c}\) is optimal within the Orlicz scale for nonnegative measures. Indeed, let \(\Phi\) be an N-function and assume that Theorem \ref{Thm1}(ii) holds for every nonnegative measure \(\mu\). Fix a ball \(B_R\Subset\Omega\). For any \(u\in W_0^{1,1}(B_R)\), extended by zero to \(\mathbb R^d\), set
\[
\rho:=1+|u|,\quad \mu:=\rho\,dx,\quad
\mathbf B:=\frac{\nabla\rho}{\rho},\quad \mathbf V=\nu=0.
\]
Since \(\rho\in W_{\mathrm{loc}}^{1,1}(\Omega)\) and \(\rho\geq1\), \(\mu\) is a nonnegative Radon measure satisfying \eqref{eq:BB}, as \(\mathbf B\rho=\nabla\rho\) and \(\|\mathbf B\|_{L^1(\Omega,\mu)}=\|\nabla\rho\|_{L^1(\Omega)}\leq\|\nabla u\|_{L^1(B_R)}<\infty\). By assumption, \(1+|u|=\rho\in L^\Phi(B_R)\), hence \(u\in L^\Phi(B_R)\). The closed graph theorem yields \(W_0^{1,1}(B_R)\hookrightarrow L^\Phi(B_R)\). Since \(L^{d_c}(B_R)\) is the optimal Orlicz target space for \(W_0^{1,1}(B_R)\) (see \cite[Section 1.2]{musil2023optimality}), we obtain
\[
L^{d_c}(B_R)\hookrightarrow L^\Phi(B_R).
\]
Consequently, \(\Phi(t)\lesssim t^{d_c}\) for sufficiently large \(t\).
\end{enumerate}
\end{remk}
\begin{lemma}\label{lemma:equiv}
Let \(E\subset\mathbb R^d\) be a nonempty bounded set, and let \(s>0\). There exists a function \(\Phi_s\in C^\infty(\mathbb R^d,[0,1])\) such that \(\Phi_s=1\) in a neighborhood of \(E\),
\[
\operatorname{supp}\Phi_s
\subset \bigcup_{a\in E}B_s(a),\qquad 
\|D^\alpha\Phi_s\|_{L^\infty(\mathbb R^d)}
\asymp s^{-|\alpha|}
\qquad\text{for every }\alpha\in\mathbb N_0^d,
\]
where the equivalence constants are independent of \(E\) and \(s\).
\end{lemma}
\begin{proof}
Let \(\eta\in C_c^\infty(B_{1/2})\) be nonnegative with \(\int_{\mathbb R^d}\eta\,dx=1\). For \(\varepsilon>0\), set
\[
\eta_\varepsilon(x):=\varepsilon^{-d}\eta(x/\varepsilon),
\qquad E_\varepsilon:=\bigcup_{a\in E}B_\varepsilon(a).
\]
Define \(\Phi_s:=\mathbf1_{E_{s/2}}*\eta_{s/2}\). Since \(\operatorname{supp}\eta_{s/2}\Subset B_{s/4}\), we have
\[
\Phi_s\in C_c^\infty(\mathbb R^d,[0,1]),\quad
\Phi_s=1\text{ on }E_{s/4},\quad
\operatorname{supp}\Phi_s\subset E_{3s/4}\subset E_s.
\]
By Young's inequality, for every \(\alpha\in\mathbb N_0^d\),
\[
\|D^\alpha\Phi_s\|_{L^\infty(\mathbb R^d)}\leq\|\mathbf1_{E_{s/2}}\|_{L^\infty(\mathbb R^d})
\|D^\alpha\eta_{s/2}\|_{L^1(\mathbb R^d)}.
\]
Since \(E_{s/2}\) is a nonempty open set, we have \(\|\mathbf{1}_{E_{s/2}}\|_{L^\infty(\mathbb R^d)}=1\). Moreover, since
\[
D^\alpha\eta_{s/2}(x)
=\left(\frac{2}{s}\right)^{d+|\alpha|}
(D^\alpha\eta)(2x/s),
\]
the change of variables \(z=2x/s\) yields
\[
\|D^\alpha\eta_{s/2}\|_{L^1(\mathbb R^d)}
=\left(\frac{2}{s}\right)^{d+|\alpha|}
\int_{\mathbb R^d}|(D^\alpha\eta)(2x/s)|\,dx=2^{|\alpha|}s^{-|\alpha|}
\|D^\alpha\eta\|_{L^1(\mathbb R^d)}.
\]
Consequently,
\[
\|D^\alpha\Phi_s\|_{L^\infty(\mathbb R^d)}
\leq 2^{|\alpha|}
\|D^\alpha\eta\|_{L^1(\mathbb R^d)}s^{-|\alpha|}.
\]
For the reverse estimate, set
\[
v:=\frac1{\sqrt d}(1,\ldots,1),\qquad
M:=\sup_{a\in E}v\cdot a,\qquad h:=2\sqrt d\,s.
\]
Since \(E\) is nonempty and bounded, \(M\) is finite and there exists \(x_0\in E\) such that \(v\cdot x_0>M-s/2\). Moreover, \(E_s\subset\{y\in\mathbb R^d:v\cdot y<M+s\}\). For every \(\beta\in\mathbb N_0^d\setminus\{0\}\), we have
\[
v\cdot(x_0+h\beta)
=v\cdot x_0+2s|\beta|>M-s/2+2s|\beta|\geq M+3s/2>M+s.
\]
Thus \(\Phi_s(x_0)=1\) and \(\Phi_s(x_0+h\beta)=0\) for every \(\beta\in\mathbb N_0^d\setminus\{0\}\).

For \(\alpha\in\mathbb N_0^d\setminus\{0\}\), let \(\Delta_h^\alpha:=\prod_{j=1}^d\Delta_{he_j}^{\alpha_j}\), where \(\Delta_{he_j}f(x):=f(x+he_j)-f(x)\). By \cite[Lemma A.8(1)–(2), p. 152]{albrecht2024kernel}, with the corresponding normalization,
\[
1=\left|\sum_{\beta\leq\alpha}
(-1)^{|\alpha|-|\beta|}
\binom{\alpha}{\beta}\Phi_s(x_0+h\beta)\right|=|\Delta_h^\alpha\Phi_s(x_0)|\leq h^{|\alpha|}
\|D^\alpha\Phi_s\|_{L^\infty(\mathbb R^d)}.
\]
Consequently,
\[
(2\sqrt d)^{-|\alpha|}s^{-|\alpha|}\leq\|D^\alpha\Phi_s\|_{L^\infty(\mathbb R^d)}\leq2^{|\alpha|}
\|D^\alpha\eta\|_{L^1(\mathbb R^d)}s^{-|\alpha|}.
\]
\end{proof}
\subsection{Local Interpolation Estimate}\label{sous4.1}
Let \(x_0\in\Omega\) and \(a>0\) be such that \(B_{3a/2}(x_0)\Subset\Omega\). Set \(D_0:=B_{3a/2}(x_0)\). By Theorem \ref{Thm1}, \(\rho\in L^1(D_0)\). Let \(\eta\in C_c^\infty(B_{1/2})\) be a standard mollifier. For \(\varepsilon>0\), set
\[
\eta_\varepsilon(x):=\varepsilon^{-d}\eta(x/\varepsilon),
\qquad
\rho_\varepsilon:=(\mathbf1_{D_0}|\rho|)*\eta_\varepsilon.
\]
Extending \(\mathbf1_{D_0}|\rho|\) by zero to \(\mathbb R^d\), we have \(\rho_\varepsilon\in C_c^\infty(\mathbb R^d)\), \(\rho_\varepsilon\geq0\), and by Young's inequality,
\[
\|\rho_\varepsilon\|_{L^\infty(\mathbb R^d)}
\leq
\|\eta_\varepsilon\|_{L^\infty(\mathbb R^d)}
\|\rho\|_{L^1(D_0)}<\infty.
\]
For \(s\in[a,3a/2]\), set
\[
M_\varepsilon(s):=
\max\left\{1,\|\rho_\varepsilon\|_{L^\infty(B_s(x_0))}\right\}.
\]
\begin{lemma}\label{Interp.lemma}
Under the assumptions of Theorem \ref{Thm2}, suppose that \(\mathcal I_{\psi,1}^{\infty}<\infty\). For every \(\delta\in(0,1)\), there exists \(C_\delta>0\) such that
\[
M_\varepsilon(r)
\leq\delta M_\varepsilon(R)
+\frac{C_\delta}{(R-r)^{d+1}}
\]
for all \(a\leq r<R\leq3a/2\) and \(0<\varepsilon<(R-r)/4\).
\end{lemma}
\begin{proof}
Fix \(a\leq r<R\leq 3a/2\) and set \(h=R-r\). Applying Lemma \ref{lemma:equiv} with \(E=B_{r+h/4}(x_0)\) and \(s=h/2\), we obtain \(\chi\in C_c^\infty(B_R(x_0),[0,1])\) such that
\[
\chi=1\ \text{on }B_{r+h/4}(x_0),\qquad
\operatorname{supp}\chi\subset B_{R-h/4}(x_0).
\] Moreover
\[
\|\nabla\chi\|_{L^\infty(\RR^d;\RR^d)}\asymp h^{-1},
\qquad
\|\Delta\chi\|_{L^\infty(\RR^d)}\lesssim{h^{-2}},
\]
where the equivalence constants are independent of  \(r,R,\varepsilon\) and \(\delta\).

By \(\eqref{eq:BB}\) and the product rule, we have, in \(\mathcal D'(\Omega)\),
\[
\begin{aligned}
\Delta(\chi\rho)
={}&\operatorname{div}(\chi\mathbf B\rho)
+2\operatorname{div}(\rho\nabla\chi)\\
&-\rho\mathbf B\cdot\nabla\chi-\chi\mathbf V\rho
+\chi\nu-\rho\Delta\chi.
\end{aligned}
\]
Extending all terms by zero to \(\mathbb R^d\) and using \(\mathbf k_d*\Delta(\chi\rho)=(\Delta\mathbf k_d)*(\chi\rho)=\chi\rho\), we obtain
\[
\chi\rho
=\sum_{i=1}^d\partial_i \mathbf{k}_d*(\chi \mathbf B^i\rho)
-\mathbf{k}_d*(\chi\mathbf V\rho)
+\mathbf{k}_d*(\chi\nu)+ \mathcal R_\chi,
\]
where
\[
\mathcal R_\chi
=2\sum_{i=1}^d\partial_i \mathbf{k}_d*(\rho\,\partial_i\chi)
-\mathbf{k}_d*(\rho\mathbf B\cdot\nabla\chi+\rho\Delta\chi).
\]
For \(0<\varepsilon<h/4\), we have \(B_r(x_0)-\operatorname{supp}\eta_\varepsilon\subset B_{r+h/4}(x_0)\). Consequently, for every \(x\in B_r(x_0)\),
\[
\begin{aligned}
\rho_\varepsilon(x)
=(|\chi\rho|*\eta_\varepsilon)(x)&\leq\sum_{i=1}^d(|\partial_i\mathbf k_d|*\mathcal B_{i,\varepsilon})(x)
+(|\mathbf k_d|*\mathcal V_\varepsilon)(x)\\
&\quad+(|\mathbf k_d|*\mathcal N_\varepsilon)(x)
+(|\mathcal R_\chi|*\eta_\varepsilon)(x)\\
&=:I_{1,\varepsilon}(x)+I_{2,\varepsilon}(x)
+I_{3,\varepsilon}(x)+I_{4,\varepsilon}(x),
\end{aligned}
\]
where
\[
\mathcal B_{i,\varepsilon}:=(\chi|\mathbf B^i||\rho|)*\eta_\varepsilon,\qquad 
\mathcal V_\varepsilon:=(\chi|\mathbf V||\rho|)*\eta_\varepsilon,\qquad
\mathcal N_\varepsilon:=(\chi|\nu|)*\eta_\varepsilon.
\]
Since \(\operatorname{supp}\chi\subset B_{R-h/4}(x_0)\) and \(\operatorname{supp}\eta_\varepsilon\subset B_{\varepsilon/2}\), these three regularized functions are supported in \(B_R(x_0)\). Consequently,
\[
\|\rho_\varepsilon\|_{L^\infty(B_r(x_0))}
\leq\sum_{j=1}^4
\|I_{j,\varepsilon}\|_{L^\infty(B_r(x_0))}.
\]
We first establish a common estimate for \(\mathcal B_{i,\varepsilon}\) and \(\mathcal V_\varepsilon\). Let \(A\) be an N-function satisfying \(A\in\Delta_2\) and let \(F\in L^A(D_0,\mu)\). Set
\[
\mathcal F_\varepsilon:=(\chi|F||\rho|)*\eta_\varepsilon,
\qquad M:=M_\varepsilon(R).
\]
Let \(\lambda_F>0\) satisfy
\[
\int_{D_0}A\left(\frac{|F(y)|}{\lambda_F}\right)
|\rho(y)|\,dy\leq1.
\] 
Since \(A\in\Delta_2\), there exist \(c_A\geq1\) and \(p_A>1\) such that
\[
A(st)\leq c_As^{p_A}A(t),
\qquad s\geq1,\quad t\geq0.
\]
Set \(\theta_A:=1-1/p_A\in(0,1)\). For every \(x\in B_R(x_0)\),
\[
\frac1M\int_{D_0}|\rho(y)|\eta_\varepsilon(x-y)\,dy
=\frac{\rho_\varepsilon(x)}M\leq1.
\]
By Jensen's inequality, assigning the remaining mass to zero, and using \(0\leq\chi\leq1\), we obtain
\[
\begin{aligned}
A\left(\frac{\mathcal F_\varepsilon(x)}
{\lambda_F M^{\theta_A}}\right)
&\leq c_AM
A\left(\frac{\mathcal F_\varepsilon(x)}{\lambda_F M}\right)\\
&\leq c_A\int_{D_0}
A\left(\frac{|F(y)|}{\lambda_F}\right)
|\rho(y)|\eta_\varepsilon(x-y)\,dy.
\end{aligned}
\]
Integrating over \(B_R(x_0)\) and applying Tonelli's theorem, we get
\[
\begin{aligned}
\int_{B_R(x_0)}
A\left(\frac{\mathcal F_\varepsilon(x)}
{\lambda_F M^{\theta_A}}\right)dx
&\leq c_A\int_{D_0}
A\left(\frac{|F(y)|}{\lambda_F}\right)
|\rho(y)|\,dy\leq c_A.
\end{aligned}
\]
By convexity of \(A\) and the definition of the Luxemburg norm,
\[
\|\mathcal F_\varepsilon\|_{L^A(B_R(x_0))}
\leq c_A\lambda_F M_\varepsilon(R)^{\theta_A}.
\]
Applying this estimate with \((A,F)=(\psi,\mathbf B^i)\) and \((\gamma,\mathbf V)\), respectively, yields
\[
\|\mathcal B_{i,\varepsilon}\|_{L^\psi(B_R(x_0))}
\leq c_\psi\lambda_{\mathbf B}
M_\varepsilon(R)^{\theta_\psi},\qquad
\|\mathcal V_\varepsilon\|_{L^\gamma(B_R(x_0))}
\leq c_\gamma\lambda_{\mathbf V}
M_\varepsilon(R)^{\theta_\gamma},
\]
where \(\theta_\psi,\theta_\gamma\in(0,1)\) and \(\lambda_{\mathbf B},\lambda_{\mathbf V}>0\) satisfy
\[
\int_{D_0}\psi\left(\frac{|\mathbf B(y)|}{\lambda_{\mathbf B}}\right)
|\rho(y)|\,dy\leq1,\qquad 
\int_{D_0}\gamma\left(\frac{|\mathbf V(y)|}{\lambda_{\mathbf V}}\right)
|\rho(y)|\,dy\leq1.
\]
By Lemma \ref{lemma20} and the condition \(\mathcal I_{\psi,1}^{\infty}<\infty\),
\[
K_a:=\|\nabla\mathbf k_d\|_{L^{\psi^*}(B_{3a};\mathbb R^d)}
<\infty.
\]
Since \(x-B_R(x_0)\subset B_{3a}\) for every \(x\in B_r(x_0)\), the Orlicz–Hölder inequality gives
\[
\|I_{1,\varepsilon}\|_{L^\infty(B_r(x_0))}
\leq2K_a\sum_{i=1}^d
\|\mathcal B_{i,\varepsilon}\|_{L^\psi(B_R(x_0))}\leq C_1M_\varepsilon(R)^{\theta_\psi},
\tag{IN.1}
\]
where \(C_1:=2dK_ac_\psi\lambda_{\mathbf B}\) is independent of \(r,R,\varepsilon\).

By the explicit expression of the fundamental solution,
\[
|\mathbf k_d(z)|\lesssim1+|\nabla\mathbf k_d(z)|,
\qquad z\in B_{3a}\setminus\{0\}.
\]
Since \(\mathbf k_d\in W_{\mathrm{loc}}^{1,1}(\mathbb R^d)\) and \(|\nabla\mathbf k_d|\in L^{\psi^*}(B_{3a})\), we have \(\mathbf k_d\in W^{1,\psi^*}(B_{3a})\). By Lemma \ref{lemma1} and \(p_{\psi^*}^{+}<d\),
\[
W^{1,\psi^*}(B_{3a})
\hookrightarrow L^{(\psi^*)_d}(B_{3a})
=L^{\gamma^*}(B_{3a}).
\]
Consequently, \(K_a':=\|\mathbf k_d\|_{L^{\gamma^*}(B_{3a})}<\infty\). By the Orlicz–Hölder inequality and the preceding estimate for \(\mathcal V_\varepsilon\),
\[
\begin{aligned}
\|I_{2,\varepsilon}\|_{L^\infty(B_r(x_0))}\leq2K_a'\|\mathcal V_\varepsilon\|_{L^\gamma(B_R(x_0))}\le C_2 M_\varepsilon(R)^{\theta_\gamma},
\end{aligned}
\tag{IN.2}
\]
where \(C_2:=2K_a'c_\gamma\lambda_{\mathbf V}\) is independent of \(r,R,\varepsilon\).

Since \(\nu\in L^\gamma(D_0)\), Jensen's inequality and Tonelli's theorem yield, for every \(\lambda>0\),
\[
\begin{aligned}
\int_{B_R(x_0)}\gamma\left(\frac{\mathcal N_\varepsilon(x)}{\lambda}\right)dx
&\leq\int_{D_0}\gamma\left(\frac{|\nu(y)|}{\lambda}\right)
\left(\int_{B_R(x_0)}\eta_\varepsilon(x-y)\,dx\right)dy\\
&\leq\int_{D_0}\gamma\left(\frac{|\nu(y)|}{\lambda}\right)dy.
\end{aligned}
\]
Hence \(\|\mathcal N_\varepsilon\|_{L^\gamma(B_R(x_0))}\leq\|\nu\|_{L^\gamma(D_0)}\). Therefore,
\[
\|I_{3,\varepsilon}\|_{L^\infty(B_r(x_0))}\leq2K_a'\|\mathcal N_\varepsilon\|_{L^\gamma(B_R(x_0))}\leq2K_a'\|\nu\|_{L^\gamma(D_0)}:=C_3.
\tag{IN.3}
\]
Here \(C_3\) is independent of \(r,R,\varepsilon\).

Finally, since \(I_{4,\varepsilon}=|\mathcal R_\chi|*\eta_\varepsilon\) and \(\operatorname{supp}\eta_\varepsilon\subset B_{\varepsilon/2}\),
\[
\|I_{4,\varepsilon}\|_{L^\infty(B_r(x_0))}
\leq\|\mathcal R_\chi\|_{L^\infty(B_{r+\varepsilon/2}(x_0))}.
\]
By the choice of \(\chi\),
\[
\operatorname{supp}\nabla\chi\cup\operatorname{supp}\Delta\chi
\subset B_{R-h/4}(x_0)\setminus B_{r+h/4}(x_0).
\]
For \(x\in B_{r+\varepsilon/2}(x_0)\) and \(y\in\operatorname{supp}\nabla\chi\cup\operatorname{supp}\Delta\chi\),
\[
\frac h8<\frac h4-\frac\varepsilon2
\leq|x-y|\leq2R\leq3a.
\]
The explicit expressions of \(\mathbf k_d\) and \(\nabla\mathbf k_d\) therefore yield
\[
|\mathbf k_d(x-y)|+|\nabla\mathbf k_d(x-y)|
\leq C_{a,d}h^{1-d},
\]
where \(C_{a,d}\) is independent of \(r,R,\varepsilon\).
Using the definition of \(\mathcal R_\chi\) and the derivative estimates for \(\chi\), we obtain
\[
\begin{aligned}
\|\mathcal R_\chi\|_{L^\infty(B_{r+\varepsilon/2}(x_0))}
&\quad\leq C_{a,d}h^{1-d}
\Big[
\|\nabla\chi\|_{L^\infty(\mathbb R^d;\mathbb R^d)}
\big(2\|\rho\|_{L^1(D_0)}
+\|\mathbf B\rho\|_{L^1(D_0;\mathbb R^d)}\big)\\
&\qquad\qquad+
\|\Delta\chi\|_{L^\infty(\mathbb R^d)}
\|\rho\|_{L^1(D_0)}
\Big]\\
&\quad\leq\frac{C_{a,d}C_{d,1}}{h^d}
\big(2\|\rho\|_{L^1(D_0)}
+\|\mathbf B\rho\|_{L^1(D_0;\mathbb R^d)}\big)\\
&\qquad\qquad+
\frac{C_{a,d}C_{d,2}}{h^{d+1}}
\|\rho\|_{L^1(D_0)}.
\end{aligned}
\]
Here \(C_{d,1}\) and \(C_{d,2}\) are the upper bound constants provided by Lemma \ref{lemma:equiv}.
Since \(h=R-r\leq a/2\), it follows that
\[
\|I_{4,\varepsilon}\|_{L^\infty(B_r(x_0))}
\leq\frac{C_4}{(R-r)^{d+1}},
\tag{IN.4}
\]
where
\[
C_4:=C_{a,d}\Big\{
\frac a2 C_{d,1}
\big(2\|\rho\|_{L^1(D_0)}
+\|\mathbf B\rho\|_{L^1(D_0;\mathbb R^d)}\big)+C_{d,2}\|\rho\|_{L^1(D_0)}
\Big\}
\]
is finite and independent of \(r,R,\varepsilon\).

Set \(\theta:=\max\{\theta_\psi,\theta_\gamma\}\in(0,1)\). Since \(M_\varepsilon(R)\geq1\), estimates (IN.1)–(IN.4) yield
\[
M_\varepsilon(r)
\leq(C_1+C_2)M_\varepsilon(R)^\theta
+1+C_3+\frac{C_4}{(R-r)^{d+1}}.
\]
Since \(0<\theta<1\), Young's inequality implies that, for every \(\delta\in(0,1)\), there exists \(A_\delta>0\) such that
\[
(C_1+C_2)t^\theta\leq\delta t+A_\delta,
\qquad t\geq1.
\]
Consequently,
\[
M_\varepsilon(r)
\leq\delta M_\varepsilon(R)
+A_\delta+1+C_3
+\frac{C_4}{(R-r)^{d+1}}.
\]
Since \(R-r\leq a/2\), we conclude that
\[
M_\varepsilon(r)
\leq\delta M_\varepsilon(R)
+\frac{C_\delta}{(R-r)^{d+1}},
\]
where
\[
C_\delta:=C_4+
\left(\frac a2\right)^{d+1}(A_\delta+1+C_3)
\]
is independent of \(r,R,\varepsilon\).
\end{proof}
\subsection{Local Boundedness}\label{sous4.2} Fix \(a\le r<R\le 3a/2\), set \(h:=R-r\) and \(m:=d+1\), and define
\[
s_j:=r+h(1-2^{-j}),\qquad j\ge0.
\]
Then \(s_0=r\), \(s_j\uparrow R\), and \(s_{j+1}-s_j=h2^{-(j+1)}\). Choose \(\delta:=2^{-(m+1)}\) and, for each \(N\ge1\), set
\[
\varepsilon_N:=\frac{h}{8\cdot2^N}.
\]
Since \(\varepsilon_N<(s_{j+1}-s_j)/4\) for \(0\le j<N\), Lemma \ref{Interp.lemma} yields
\[
M_{\varepsilon_N}(s_j)
\le \delta M_{\varepsilon_N}(s_{j+1})
+\frac{C_\delta\,2^{m(j+1)}}{h^m}.
\]
Iterating from \(j=0\) to \(N-1\), we obtain
\[
M_{\varepsilon_N}(r)\le \delta^N M_{\varepsilon_N}(s_N)
+\frac{2^mC_\delta}{h^m}
\sum_{j=0}^{N-1}(\delta2^m)^j\le \delta^N M_{\varepsilon_N}(s_N)
+\frac{2^{m+1}C_\delta}{h^m}.
\]
Since
\[
M_{\varepsilon_N}(s_N)
\le 1+\varepsilon_N^{-d}\|\eta\|_{L^\infty(\RR^d)}
\|\rho\|_{L^1(D_0)},
\]
we have 
\[
\delta^N M_{\varepsilon_N}(s_N)
\le \delta^N+
\left(\frac8h\right)^d
\|\eta\|_{L^\infty(\RR^d)}\|\rho\|_{L^1(D_0)}
(2^d\delta)^N\longrightarrow 0
\qquad\text{as }N\to\infty.
\]
Therefore
\[
\limsup_{N\to\infty}M_{\varepsilon_N}(r)
\le\frac{2^{m+1}C_\delta}{h^m}<\infty.
\]
Since \(\varepsilon_N\to0\), we have \(\rho_{\varepsilon_N}\to|\rho|\) in \(L^1(B_r(x_0))\). Passing to an almost everywhere convergent subsequence yields
\[
\|\rho\|_{L^\infty(B_r(x_0))}
\le\frac{2^{m+1}C_\delta}{h^m}<\infty.
\]
As \(x_0\in\Omega\) is arbitrary, it follows that
\[
\rho\in L^\infty_{\mathrm{loc}}(\Omega).
\] 
\begin{proof}[Proof of Theorem~\ref{Thm2}](\textit{Sufficiency}).
Let \(U\Subset\Omega\) be a bounded open set and set
\[
c_U:=\max\{1,\|\rho\|_{L^\infty(U)}\}.
\]
By the local boundedness established above, \(c_U<\infty\). Since \(|\rho|/c_U\le1\) almost everywhere in \(U\), convexity of \(\psi\) yields
\[
\begin{aligned}
\int_U\psi\left(\frac{|\mathbf B\rho|}{c_U\lambda_{\mathbf B}}\right)dx
&\le\int_U\frac{|\rho|}{c_U}
\psi\left(\frac{|\mathbf B|}{\lambda_{\mathbf B}}\right)dx\le\int_U\psi\left(\frac{|\mathbf B|}{\lambda_{\mathbf B}}\right)|\rho| dx
\le1,
\end{aligned}
\]
for a suitable \(\lambda_{\mathbf B}>0\). Thus \(\mathbf B\rho\in L^\psi_{\mathrm{loc}}(\Omega)\). The same argument, applied to \(\gamma\), gives \(\mathbf V\rho\in L^\gamma_{\mathrm{loc}}(\Omega)\). The inverse relation given in Section \ref{sec1} yields \(p_\gamma^+<d\) and, by Lemma \ref{lemma1}, \(\gamma_d\asymp\psi\). Hence Lemmas \ref{lemma2} and \ref{lemma3}(ii) give
\[
\mathbf V\rho,\nu\in H_{\mathrm{loc}}^{-1,\psi}(\Omega),
\qquad
\operatorname{div}(\mathbf B\rho)\in H_{\mathrm{loc}}^{-1,\psi}(\Omega).
\]
Combining these inclusions with \(\eqref{eq:BB}\), we obtain
\[
\Delta\rho
\in H^{-1,\psi}_{\mathrm{loc}}(\Omega).
\]
Applying Lemma \ref{lemma3}(i), we obtain
\[
\rho\in H^{1,\psi}_{\mathrm{loc}}(\Omega).
\]
Since \(\mathcal I_{\psi,1}^{\infty}<\infty\), the Orlicz–Sobolev embedding gives
\[
H_{\mathrm{loc}}^{1,\psi}(\Omega)
\hookrightarrow C_{\mathrm{loc}}^{\varpi_\psi}(\Omega).
\]
(\textit{Necessity}). Suppose that \(\mathcal I_{\psi,1}^{\infty}=\infty\). By translation, we may assume that \(B_R\Subset\Omega\) for some \(R>0\). Lemma \ref{lemma20} gives \(|x|^{1-d}\notin L^{\psi^*}(B_R)\). By Orlicz duality, there exists a nonnegative function \(g\in L^\psi(B_R)\) such that
\[
\int_{B_R}g(x)|x|^{1-d}\,dx=\infty.
\]
By spherical averaging and Jensen's inequality, we may assume that \(g\) is radial. Identifying \(g\) with its radial profile, polar coordinates give \(\int_0^R g(s)\,ds=\infty\). Define
\[
u(x):=
\begin{cases}
\displaystyle\int_{|x|}^{R}g(s)\,ds,
&0<|x|<R,\\[6pt]
0,&x=0\ \text{or}\ |x|\geq R.
\end{cases}
\]
Since \(g\in L^1(B_R)\), we have \(g\in L^1((r,R))\) for every \(r\in(0,R)\). Moreover, Tonelli's theorem yields
\[
\|u\|_{L^1(\mathbb R^d)}
=\frac{|\mathbb S^{d-1}|}{d}
\int_0^R g(s)s^d\,ds
\leq\frac Rd\|g\|_{L^1(B_R)}.
\]
For every \(\varphi\in C_c^\infty(\mathbb R^d)\) and \(i\in\{1,\ldots,d\}\), Fubini's theorem and the Gauss–Green formula yield
\[
\begin{aligned}
\int_{\mathbb R^d}u(x)\partial_i\varphi(x)\,dx
&=\int_{B_R}\int_{|x|}^R
g(s)\partial_i\varphi(x)\,ds\,dx\\[5pt]
&=\int_0^R g(s)
\int_{B_s}\partial_i\varphi(x)\,dx\,ds\\[5pt]
&=\int_0^R g(s)
\int_{\partial B_s}\varphi(x)
\frac{x_i}{|x|}\,d\sigma(x)\,ds\\[5pt]
&=\int_0^R\int_{\mathbb S^{d-1}}
g(s)\varphi(s\omega)\omega_i
s^{d-1}\,d\sigma(\omega)\,ds\\[5pt]
&=\int_{B_R}g(|x|)
\frac{x_i}{|x|}\varphi(x)\,dx.
\end{aligned}
\]
Here, Fubini's theorem applies since \(u\in L^1(\mathbb R^d)\) and \(\partial_i\varphi\in L^\infty(\mathbb R^d)\). Consequently,
\[
\nabla u(x)=
-g(|x|)\frac{x}{|x|}\mathbf1_{B_R}(x)
\]
in the distributional sense, where \(g\) is extended by zero outside \(B_R\). Hence \(u\in W^{1,1}(\mathbb R^d)\) and \(|\nabla u|=g\mathbf1_{B_R}\) almost everywhere. Set
\[
\rho:=1+u,\qquad
\mu:=\rho\,dx,\qquad
\mathbf B:=\frac{\nabla\rho}{\rho},
\qquad \mathbf V=\nu=0.
\]
Since \(\rho\in L^1_{\mathrm{loc}}(\Omega)\) and \(\rho\geq1\), \(\mu\) is a positive Radon measure. Moreover, \(\mathbf B\rho=\nabla\rho\) implies that \(\mathcal L^*\mu=0\) in \(\Omega\). By convexity of \(\psi\) and since \(\rho\geq1\), we obtain
\[
\int_\Omega\psi\left(\frac{|\mathbf B|}{\lambda}\right)d\mu
=\int_\Omega
\psi\left(\frac{|\nabla\rho|}{\lambda\rho}\right)
\rho\,dx\leq\int_{B_R}\psi\left(\frac{g}{\lambda}\right)dx
<\infty
\]
for a suitable \(\lambda>0\). Hence \(|\mathbf B|\in L^\psi(\Omega,\mu)\). However, by the monotone convergence theorem,
\[
\lim_{|x|\to0}\rho(x)
=1+\int_0^R g(s)\,ds=\infty.
\]
Consequently, \(\rho\notin L^\infty_{\mathrm{loc}}(\Omega)\).
\end{proof}
\begin{remk}(\textit{The two-dimensional critical case})\label{remk2}. The index condition \(p_{\psi^*}^{+}<d\) in Theorem \ref{Thm2} is not necessary for the regularity conclusion. Indeed, let \(d=2\) and
\[
\psi(t)\asymp_{\infty}t^2(\log t)^\alpha,
\qquad \alpha>1.
\]
Then \(\mathcal I_{\psi,1}^{\infty}<\infty\), whereas \(p_{\psi^*}^{+}\geq2\). We choose \(\psi\) near zero so that \(\psi^*(t)\asymp_0 t^{3/2}\), which gives \(\psi\in\Delta_2\cap\nabla_2\) and \(\mathcal I_{\psi^*,1}^{0}<\infty\). The associated function \(\gamma=[(\psi^*)_2]^*\) satisfies
\[
\gamma(t)\asymp_\infty t(\log t)^{\frac{\alpha+1}{2}},
\qquad
\gamma\in\Delta_2,\quad \gamma\notin\nabla_2.
\]
By \cite[Theorem~3.9, p.~63]{cianchi1999some} and duality, we obtain
\[
W^{1,\psi^*}(B_{3a})\hookrightarrow L^{\gamma^*}(B_{3a}),
\qquad
L^\gamma_{\mathrm{loc}}(\Omega)\hookrightarrow H^{-1,\psi}_{\mathrm{loc}}(\Omega).
\]
The first embedding ensures \(K_a'<\infty\), while the second replaces the application of Lemma \ref{lemma2}. Since $\mathrm{(IN.2)}$ requires only \(\gamma\in\Delta_2\), estimates $\mathrm{(IN.1)}–\mathrm{(IN.4)}$ remain valid without the index restriction. Thus, assuming that
\[
|\mathbf B|\in L^\psi_{\mathrm{loc}}(\Omega,\mu),
\quad
\mathbf V\in L^\gamma_{\mathrm{loc}}(\Omega,\mu),
\quad
\nu\in L^\gamma_{\mathrm{loc}}(\Omega,dx),
\]
the proof of Theorem \ref{Thm2} yields
\[
\mu=\rho\,dx,\qquad
\rho\in H^{1,\psi}_{\mathrm{loc}}(\Omega)
\hookrightarrow C^{\varpi_\psi}_{\mathrm{loc}}(\Omega),
\]
where
\[
\varpi_\psi(r)\asymp
\left(\log\frac1r\right)^{-\frac{\alpha-1}{2}}
\qquad\text{as }r\to0^+.
\]
\end{remk}
\section{\(L^r(\mu)\)-UNIQUENESS OF DIRICHLET OPERATORS}\label{sec5}
Let \(d\ge2\) and let \(\mu\) be a measure on \(\mathbb R^d\) with density \(\rho=\phi^2\), where \(\phi\in H_{\mathrm{loc}}^{1,2}(\mathbb R^d)\) and \(\rho\) is locally uniformly positive. Let \(\psi\) satisfy the assumptions of Theorem \ref{Thm2} with \(\mathcal I_{\psi,1}^{\infty}<\infty\). Assume that
\[
\mathbf B=\frac{\nabla\rho}{\rho},
\qquad
|\mathbf B|\in L^\psi_{\mathrm{loc}}(\mathbb R^d,\mu).
\]
Consider the Dirichlet operator
\[
\mathcal G_\rho\varphi
=\Delta\varphi+\mathbf B\cdot\nabla\varphi,
\qquad \varphi\in C_c^\infty(\mathbb R^d).
\]
The condition \(\mathcal I_{\psi,1}^{\infty}<\infty\) implies that \(\psi(t)\ge ct^d\) for sufficiently large \(t\). Consequently,
\[
|\mathbf B|\in L^d_{\mathrm{loc}}(\mathbb R^d,\mu)
\subset L^r_{\mathrm{loc}}(\mathbb R^d,\mu),
\qquad 1\le r\le d.
\]
For every \(\varphi\in C_c^\infty(\mathbb R^d)\), setting \(K=\operatorname{supp}\varphi\), we obtain
\[
\begin{aligned}
\|\mathcal G_\rho\varphi\|_{L^r(\mathbb R^d,\mu)}
&\le \|\Delta\varphi\|_{L^r(K,\mu)}
+\|\mathbf B\cdot\nabla\varphi\|_{L^r(K,\mu)}\\
&\le \mu(K)^{1/r}
\|\Delta\varphi\|_{L^\infty(\mathbb R^d)}+
\|\nabla\varphi\|_{L^\infty(\mathbb R^d;\mathbb R^d)}
\||\mathbf B|\|_{L^r(K,\mu)}
<\infty.
\end{aligned}
\]
Since \(\mu\) is a positive Radon measure, \(C_c^\infty(\mathbb R^d)\) is dense in \(L^r(\mathbb R^d,\mu)\). Therefore,
\[
\mathcal G_\rho:
C_c^\infty(\mathbb R^d)
\subset L^r(\mathbb R^d,\mu)
\longrightarrow L^r(\mathbb R^d,\mu)
\]
is a well-defined, densely defined linear operator for every \(1\le r\le d\).
\begin{propo}
\(\mathcal G_\rho\) is dissipative in \(L^r(\mathbb R^d,\mu)\) for every \(1\le r\le d\); that is,
\[
\|(\lambda I-\mathcal G_\rho)\varphi\|_{L^r(\mathbb R^d,\mu)}
\ge \lambda\|\varphi\|_{L^r(\mathbb R^d,\mu)}
\]
for every \(\lambda>0\) and \(\varphi\in C_c^\infty(\mathbb R^d)\).
\end{propo}
\begin{proof}
Let \(1\leq r\leq d\), \(\lambda>0\) and \(\varphi\in C_c^\infty(\mathbb R^d)\). For \(1<r\leq d\), Hölder's inequality yields
\[
\begin{aligned}
\lambda\|\varphi\|_{L^r(\mathbb R^d,\mu)}^r
-\int_{\mathbb R^d}|\varphi|^{r-2}\varphi \mathcal G_\rho\varphi\,d\mu
&=\int_{\mathbb R^d}|\varphi|^{r-2}\varphi
(\lambda I-\mathcal G_\rho)\varphi\,d\mu\\
&\leq
\|\varphi\|_{L^r(\mathbb R^d,\mu)}^{r-1}
\|(\lambda I-\mathcal G_\rho)\varphi\|_{L^r(\mathbb R^d,\mu)}.
\end{aligned}
\]
Thus, it suffices to prove that
\[
\int_{\mathbb R^d}|\varphi|^{r-2}\varphi \mathcal G_\rho\varphi\,d\mu
\leq0.
\]
For \(1<r<2\), the function \(t\mapsto |t|^{r-2}t\) is not differentiable at zero. To justify integration by parts, for every \(\varepsilon>0\), we define
\[
\eta_\varepsilon(t):=t(t^2+\varepsilon)^{\frac{r-2}{2}},
\qquad t\in\mathbb R.
\]
Since \(\eta_\varepsilon\in C^\infty(\mathbb R)\) and \(\eta_\varepsilon(0)=0\), we have \(\eta_\varepsilon\circ\varphi\in C_c^\infty(\mathbb R^d)\). Moreover,
\[
\eta_\varepsilon'(t)
=(t^2+\varepsilon)^{\frac{r-4}{2}}
\big(\varepsilon+(r-1)t^2\big)\geq0.
\]
Using \(\rho\in W^{1,1}_{\mathrm{loc}}(\mathbb R^d)\) and \(\nabla\rho=\rho\mathbf B\), integration by parts yields
\[
\int_{\mathbb R^d}\eta_\varepsilon(\varphi) \mathcal G_\rho\varphi\,d\mu=\int_{\mathbb R^d}\eta_\varepsilon(\varphi)
\operatorname{div}(\rho\nabla\varphi)\,dx=-\int_{\mathbb R^d}\eta_\varepsilon'(\varphi)
|\nabla\varphi|^2\,d\mu\leq0.
\]
For \(0<\varepsilon\leq1\), we have
\[
|\eta_\varepsilon(t)|\leq
\begin{cases}
|t|^{r-1},&1<r<2,\\
|t|(t^2+1)^{\frac{r-2}{2}},&r\geq2.
\end{cases}
\]
Since \(\varphi\) is bounded and \(\mathcal G_\rho\varphi\in L^1(\mathbb R^d,\mu)\), the dominated convergence theorem gives
\[
\int_{\mathbb R^d}|\varphi|^{r-2}\varphi \mathcal  G_\rho\varphi\,d\mu
=\lim_{\varepsilon\to0^+}
\int_{\mathbb R^d}\eta_\varepsilon(\varphi) \mathcal G_\rho\varphi\,d\mu\leq0.
\]
Consequently,
\[
\|(\lambda I-\mathcal G_\rho)\varphi\|_{L^r(\mathbb R^d,\mu)}
\geq\lambda\|\varphi\|_{L^r(\mathbb R^d,\mu)}.
\]
For \(r=1\), the same regularization satisfies
\[
|\eta_\varepsilon(t)|\leq1,
\qquad
\eta_\varepsilon(t)\longrightarrow\operatorname{sgn}(t)
\quad\text{as }\varepsilon\to0^+.
\]
By dominated convergence, we obtain
\[
\int_{\mathbb R^d}\operatorname{sgn}(\varphi)
\mathcal G_\rho\varphi\,d\mu\leq0.
\]
Hence,
\[
\lambda\|\varphi\|_{L^1(\mathbb R^d,\mu)}
\leq\int_{\mathbb R^d}\operatorname{sgn}(\varphi)
(\lambda I- \mathcal G_\rho)\varphi\,d\mu\leq\|(\lambda I-\mathcal G_\rho)\varphi\|_{L^1(\mathbb R^d,\mu)}.
\]
Therefore, \(\mathcal G_\rho\) is dissipative in \(L^r(\mathbb R^d,\mu)\) for every \(1\leq r\leq d\).
\end{proof}
The operator \(\mathcal G_\rho\) is said to be \(L^r(\mu)\)-unique if its closure generates a strongly continuous semigroup on \(L^r(\mathbb R^d,\mu)\); see \cite{eberle2007uniqueness}.
Since \(\mathcal G_\rho\) is densely defined and dissipative in \(L^r(\mathbb R^d,\mu)\) for \(1\le r\le d\), the Lumer–Phillips theorem \cite[Theorem II.3.15]{engel2000one} shows that its closure generates a strongly continuous contraction semigroup if and only if
\[
\overline{(I-\mathcal G_\rho)(C_c^\infty(\mathbb R^d))}
^{\,L^r(\mathbb R^d, \mu)}
=L^r(\mathbb R^d,\mu).
\]
By the Hahn–Banach theorem \cite[Corollary~1.8, Remark 5, p.~8]{brezis2011functional} and \(L^r\)-duality, this condition is equivalent to proving that every \(g\in L^{r'}(\mathbb R^d,\mu)\), with \(r'=r/(r-1)\) for \(r>1\) and \(r'=\infty\) for \(r=1\), satisfying
\[
\int_{\mathbb R^d}
g(I-\mathcal G_\rho)\varphi\,d\mu=0,
\qquad
\forall\varphi\in C_c^\infty(\mathbb R^d),
\]
vanishes \(\mu\)-almost everywhere.

The uniqueness result established below is restricted to \(1<r\le2\). In particular, for \(r=2\), the operator \(\mathcal G_\rho\) is symmetric in \(L^2(\mathbb R^d,\mu)\). Indeed, since \(\nabla\rho=\rho\mathbf B\), integration by parts yields
\[
\int_{\mathbb R^d}(\mathcal G_\rho\varphi)\zeta\,d\mu
=-\int_{\mathbb R^d}\nabla\varphi\cdot\nabla\zeta\,d\mu=\int_{\mathbb R^d}\varphi(\mathcal G_\rho\zeta)\,d\mu,
\]
for every \(\varphi,\zeta\in C_c^\infty(\mathbb R^d)\). Consequently, \(L^2(\mu)\)-uniqueness is equivalent to the essential self-adjointness of \(\mathcal G_\rho\); see \cite[Theorem X.26, p. 182]{reed1975ii}.

We have the following theorem.
\begin{theorem}\label{L^r-uniq}
Let \(d\geq 2\) and let \(\mu\) be a measure on \(\mathbb{R}^{d}\) with density \(\rho := \phi^{2}\), \(\phi \in H_{\mathrm{loc}}^{1,2}(\mathbb{R}^{d})\), which is locally uniformly positive. Let $\psi$ be an $N$-function satisfying the
$\Delta_2\cap\nabla_2$-condition such that  $\mathcal{I}_{\psi,1}^{\infty}<\infty $ and $
p_{\psi^*}^+<d$. Assume that
\[
|\mathbf B|\in L_{\mathrm{loc}}^\psi(\mathbb R^d,\mu),
\qquad
\mathbf B:=\frac{\nabla\rho}{\rho}.
\]
Then the Dirichlet operator 
 $$\mathcal{G}_\rho \Big|_{C^\infty_c(\mathbb{R}^d)}:=\Delta +\mathbf B \cdot\nabla$$
is \(L^r(\mu)\)-unique for every \(1<r\le2\).
\end{theorem}

The following lemma will be used below.
\begin{lemma}\label{lem:regularity:A}
    Let the assumptions of Theorem \ref{L^r-uniq} hold, and let \(1<r\le2\), with \(r'=r/(r-1)\). Suppose that \(g\in L^{r'}(\mathbb R^d,\mu)\) satisfies
\begin{equation}\label{eq:weak}
\int_{\mathbb R^d}(I-\mathcal G_\rho)\varphi\,g\,d\mu=0,
\qquad
\forall\varphi\in C_c^\infty(\mathbb R^d).
\end{equation}
Then $
g\in H_{\mathrm{loc}}^{1,2}(\mathbb R^d).
$
\end{lemma}
\begin{proof}
Since \(r'\geq2\) and \(\mu\) is locally finite, \(g\in L_{\mathrm{loc}}^2(\mathbb R^d,\mu)\) by Hölder's inequality. Since \(\rho=\phi^2\), we have \(\rho\in W_{\mathrm{loc}}^{1,1}(\mathbb R^d)\). Integration by parts and the identity \(\nabla\rho=\rho\mathbf B\) yield \(\mathcal G_\rho^*\mu=0\) in the distributional sense. Applying Theorem \ref{Thm2} with \(\mathbf V=0\) and \(\nu=0\), we obtain
\[
\rho\in H_{\mathrm{loc}}^{1,\psi}(\mathbb R^d)
\subset C_{\mathrm{loc}}^{\varpi_\psi}(\mathbb R^d).
\]
The local uniform positivity and continuity of \(\rho\) imply \(0<c_K\leq\rho\leq C_K<\infty\) on every compact set \(K\subset\mathbb R^d\). Hence \(g\in L_{\mathrm{loc}}^2(\mathbb R^d)\) and \(|\mathbf B|\in L_{\mathrm{loc}}^\psi(\mathbb R^d)\).

The condition \(I_{\psi,1}^{\infty}<\infty\) implies \(\psi(t)\geq ct^d\) for sufficiently large \(t\). For \(d=2\), the condition \(p_{\psi^*}^{+}<2\) implies \(p_\psi^{-}>2\). Hence \(\psi(t)\geq ct^s\) for some \(2<s<p_\psi^{-}\) and every \(t\geq1\). Therefore
\[
|\mathbf B|\in L_{\mathrm{loc}}^p(\mathbb R^d),
\qquad p=
\begin{cases}
d,&d\geq3,\\
s>2,&d=2.
\end{cases}
\]
In both cases, \(p>2\) and \(p\geq d\). Setting \(m=2p/(p-2)\), the Sobolev embedding gives
\begin{equation}\label{injection}
H^{1,2}(\mathbb R^d)\hookrightarrow L^m(\mathbb R^d). 
\end{equation}
Fix \(\chi\in C_c^\infty(\mathbb R^d)\). Choose \(\theta\in C_c^\infty(\mathbb R^d)\) such that \(0\leq\theta\leq1\) and \(\theta=1\) in a neighborhood of \(\operatorname{supp}\chi\). Define
\[
\rho_\theta=\exp(\theta\log\rho),
\qquad
\mathbf B_\theta=\frac{\nabla\rho_\theta}{\rho_\theta}.
\]
The Sobolev chain rule gives
\[
\mathbf B_\theta=\theta\mathbf B+(\log\rho)\nabla\theta.
\]
Moreover, \(\rho_\theta=\rho\) and \(\mathbf B_\theta=\mathbf B\) a.e. in a neighborhood of \(\operatorname{supp}\chi\), whereas \(\rho_\theta=1\) outside \(\operatorname{supp}\theta\). The local bounds for \(\rho\) and the compact support of \(\theta\) yield
\[
0<c\leq\rho_\theta\leq C<\infty, \qquad 
\operatorname{supp}\mathbf B_\theta
\subset\operatorname{supp}\theta,
\qquad
|\mathbf B_\theta|\in L^p(\mathbb R^d).
\]
Set \(\mathcal G_\theta=\Delta+\mathbf B_\theta\cdot\nabla\). By Hölder's inequality and \eqref{injection},
\[
\|(I-\mathcal G_\theta)u\|_{L^2(\mathbb R^d)}
\leq C(d,p)
\left(1+\||\mathbf B_\theta|\|_{L^p(\mathbb R^d)}\right)\|u\|_{H^{2,2}(\mathbb R^d)},
\]
for every \(u\in H^{2,2}(\mathbb R^d)\). Thus \(I-\mathcal G_\theta\) is bounded from \(H^{2,2}(\mathbb R^d)\) into \(L^2(\mathbb R^d)\).

By density, take \(\mathbf B_n\in C_c^\infty(\mathbb R^d;\mathbb R^d)\), supported in a common ball \(B_R\), with\[
\||\mathbf B_n-\mathbf B_\theta|\|_{L^p(\mathbb R^d)}
\longrightarrow0.
\]
The compact embedding \(H^{2,2}(B_R)\hookrightarrow H^{1,2}(B_R)\) and boundedness of \(\mathbf B_n\) imply that each \(\mathbf B_n\cdot\nabla\) is compact from \(H^{2,2}(\mathbb R^d)\) into \(L^2(\mathbb R^d)\). By \eqref{injection} and Hölder's inequality,
\[
\|(\mathbf B_n-\mathbf B_\theta)\cdot\nabla u\|_{L^2(\mathbb R^d)}\leq C\||\mathbf B_n-\mathbf B_\theta|\|_{L^p(\mathbb R^d)}\|u\|_{H^{2,2}(\mathbb R^d)}.
\]
Hence \(\mathbf B_n\cdot\nabla\to\mathbf B_\theta\cdot\nabla\) in operator norm, so \(\mathbf B_\theta\cdot\nabla\) is compact.

Let \(u\in H^{2,2}(\mathbb R^d)\) satisfy \((I-\mathcal G_\theta)u=0\). By \eqref{injection} and Hölder's inequality, \(u\rho_\theta\in H^{1,2}(\mathbb R^d)\), since \(u\nabla\rho_\theta=u\rho_\theta\mathbf B_\theta\in L^2(\mathbb R^d;\mathbb R^d)\). Integration by parts gives
\[
0=\int_{\mathbb R^d}(I-\mathcal G_\theta)u\,u\rho_\theta\,dx
=\int_{\mathbb R^d}(u^2+|\nabla u|^2)\rho_\theta\,dx\geq c\|u\|_{H^{1,2}(\mathbb R^d)}^2.
\]
Hence \(u=0\), and therefore \(\ker(I-\mathcal G_\theta)=\{0\}\). Since \(I-\Delta\) is an isomorphism by Section \ref{sec3} and \(\mathbf B_\theta\cdot\nabla\) is compact, Fredholm's alternative \cite[Chapter 6]{brezis2011functional} implies that
\[
I-\mathcal G_\theta:H^{2,2}(\mathbb R^d)
\longrightarrow L^2(\mathbb R^d)
\]
is an isomorphism. Since \(C_c^\infty(\mathbb R^d)\) is dense in \(H^{2,2}(\mathbb R^d)\), \(I-\mathcal G_\theta\) is continuous, and \(0<c\leq\rho_\theta\leq C\), we obtain
\begin{equation}\label{fredholm}
\overline{(I-\mathcal G_\theta)(C_c^\infty(\mathbb R^d))}
^{\,L^2(\mathbb R^d,\rho_\theta dx)}
=L^2(\mathbb R^d,\rho_\theta dx).
\end{equation}
Applying \eqref{eq:weak} to \(\chi\varphi\), with \(\varphi\in C_c^\infty(\mathbb R^d)\), and using the product rule together with \(\rho_\theta=\rho\) and \(\mathbf B_\theta=\mathbf B\) a.e. near \(\operatorname{supp}\chi\), we obtain
\begin{equation}\label{lax}
\int_{\mathbb R^d}\chi g(I-\mathcal G_\theta)\varphi\,\rho_\theta\,dx
=\int_{\mathbb R^d}g(\mathcal G_\rho\chi)\varphi\,\rho_\theta\,dx+2\int_{\mathbb R^d}g\nabla\chi\cdot\nabla\varphi\,\rho_\theta\,dx.
\end{equation}
Denote the right-hand side of \eqref{lax} by \(L(\varphi)\) for \(\varphi\in H^{1,2}(\mathbb R^d)\). Let \(B_R\) contain \(\operatorname{supp}\chi\). Since \(\mathcal G_\rho\chi=\Delta\chi+\mathbf B\cdot\nabla\chi\), Hölder's inequality gives
\[
|L(\varphi)|
\leq C_{\chi,\theta}\|g\|_{L^2(B_R)}
\Big(\|\varphi\|_{H^{1,2}(\mathbb R^d)}+\||\mathbf B|\|_{L^p(B_R)}
\|\varphi\|_{L^m(B_R)}\Big)\leq C\|\varphi\|_{H^{1,2}(\mathbb R^d)},
\]
where the last inequality follows from \eqref{injection}. Thus \(L\) is a continuous linear functional on \(H^{1,2}(\mathbb R^d)\). Define
\[
a(w,\varphi)=
\int_{\mathbb R^d}(w\varphi+\nabla w\cdot\nabla\varphi)
\rho_\theta\,dx,\qquad w,\varphi\in H^{1,2}(\mathbb R^d).
\]
The bounds \(0<c\leq\rho_\theta\leq C\) give
\[
|a(w,\varphi)|
\leq C\|w\|_{H^{1,2}(\mathbb R^d)}
\|\varphi\|_{H^{1,2}(\mathbb R^d)},\qquad 
a(w,w)\geq c\|w\|_{H^{1,2}(\mathbb R^d)}^2.
\]
By the Lax–Milgram theorem \cite[Corollary~5.8, p.~140]{brezis2011functional}, there exists a unique \(w\in H^{1,2}(\mathbb R^d)\) such that \(a(w,\varphi)=L(\varphi)\) for every \(\varphi\in H^{1,2}(\mathbb R^d)\).

As above, \eqref{injection} and Hölder's inequality imply \(w\rho_\theta\in H^{1,2}(\mathbb R^d)\). For every \(\varphi\in C_c^\infty(\mathbb R^d)\), integration by parts and \(\nabla\rho_\theta=\rho_\theta\mathbf B_\theta\) give 
\[
\int_{\mathbb R^d}w(I-\mathcal G_\theta)\varphi\,\rho_\theta\,dx
=a(w,\varphi)=L(\varphi).
\]
Subtracting \eqref{lax}, we obtain
\[
\int_{\mathbb R^d}(w-\chi g)(I-\mathcal G_\theta)\varphi
\,\rho_\theta\,dx=0,
\qquad \varphi\in C_c^\infty(\mathbb R^d).
\]
Since \(w-\chi g\in L^2(\mathbb R^d,\rho_\theta dx)\), the density \eqref{fredholm} implies \(w-\chi g=0\) in \(L^2(\mathbb R^d,\rho_\theta dx)\). Thus \(w=\chi g\) a.e. Hence \(\chi g\in H^{1,2}(\mathbb R^d)\). Since \(\chi\) can be chosen equal to one near any compact subset of \(\mathbb R^d\), we conclude that
\[
g\in H_{\mathrm{loc}}^{1,2}(\mathbb R^d).
\]
\end{proof}
\begin{proof}[Proof of Theorem~\ref{L^r-uniq}]
Let \(1<r\le2\), with \(r'=r/(r-1)\), and let \(g\in L^{r'}(\mathbb R^d,\mu)\) satisfy \eqref{eq:weak}. By Lemma \ref{lem:regularity:A}, \(g\in H_{\mathrm{loc}}^{1,2}(\mathbb R^d)\). Since \(\nabla\rho=\rho\mathbf B\), integration by parts in \eqref{eq:weak} yields
\begin{equation}\label{eq:suite}
\int_{\mathbb R^d}
\left(g\varphi+\nabla g\cdot\nabla\varphi\right)d\mu=0,
\qquad
\varphi\in C_c^\infty(\mathbb R^d).
\end{equation}
By the local boundedness of $\rho$ and the local Sobolev regularity of g, \eqref{eq:suite} extends by mollification to every compactly supported \(\varphi\in H^{1,2}(\mathbb R^d)\). Set \(q=r'\geq2\) and define
\[
\eta(t)=t\min\{|t|,1\}^{q-2},
\qquad t\in\mathbb R,
\]
with \(\eta(t)=t\) when \(q=2\). The function \(\eta\) is nondecreasing and Lipschitz continuous, with $\eta'(t)=(q-1)|t|^{q-2}$ for $|t|<1$ and $\eta'(t)=1$ for $|t|>1$. We set \(\eta'(\pm1)=1\). Moreover, since $q\geq2$,
\begin{equation}\label{eta}
t\eta(t)\geq0,\qquad t\eta(t)=0\iff t=0,\qquad |\eta(t)|^2\leq|t|^q\eta'(t).
\end{equation}
By Lemma \ref{lemma:equiv}, for every $R > 0$, there exists \(\zeta_R\in C_c^\infty(\mathbb R^d;[0,1])\) such that
\[
\zeta_R=1\ \text{on }B_R,
\qquad
\operatorname{supp}\zeta_R\subset B_{2R},
\qquad
\|\nabla\zeta_R\|_{L^\infty(\mathbb R^d;\mathbb R^d)}
\asymp R^{-1},
\]
where the equivalence constants are independent of \(R\). Since \(g\in H^{1,2}_{\mathrm{loc}}(\mathbb R^d)\) and $\eta$ is Lipschitz continuous, the Sobolev chain rule yields
\[
\eta(g)\in H^{1,2}_{\mathrm{loc}}(\mathbb R^d),\qquad\nabla(\eta(g))=\eta'(g)\nabla g\quad\text{a.e.}
\]
Hence \(\zeta_R^2\eta(g)\in H^{1,2}(\mathbb R^d)\) has compact support. Taking \(\varphi=\zeta_R^2\eta(g)\) in \eqref{eq:suite}, we obtain
\[0=\int_{\mathbb R^d}\zeta_R^2g\eta(g)\,d\mu+\int_{\mathbb R^d}
\zeta_R^2\eta'(g)|\nabla g|^2\,d\mu+2\int_{\mathbb R^d}
\zeta_R\eta(g)\nabla g\cdot\nabla\zeta_R\,d\mu.
\]
By Young's inequality and \eqref{eta},
\[
2\left|\int_{\mathbb R^d}
\zeta_R\eta(g)\nabla g\cdot\nabla\zeta_R\,d\mu\right|\le\int_{\mathbb R^d}
\zeta_R^2\eta'(g)|\nabla g|^2\,d\mu
+\int_{\mathbb R^d}|g|^q|\nabla\zeta_R|^2\,d\mu.
\]
Consequently,
\begin{equation}\label{AA}
0\le\int_{\mathbb R^d}\zeta_R^2g\eta(g)\,d\mu\le\int_{\mathbb R^d}|g|^q|\nabla\zeta_R|^2\,d\mu\lesssim R^{-2}
\|g\|_{L^q(\mathbb R^d,\mu)}^q.
\end{equation}
Since \(g\in L^q(\mathbb R^d,\mu)\), the right-hand side of \eqref{AA} tends to zero as \(R\to\infty\). Since \(\zeta_R\) converges pointwise to 1 \(\text{and }g\eta(g)\geq0\), Fatou's lemma yields
\[
0\leq\int_{\mathbb R^d}g\eta(g)\,d\mu \leq\liminf_{R\to\infty}\int_{\mathbb R^d}\zeta_R^2g\eta(g)\,d\mu=0.
\] 
By \eqref{eta}, we conclude that \(g=0\) $\mu$-a.e. in \(\mathbb R^d\).
\end{proof}
\section{Examples}\label{sec6}
Since all the spaces involved are local and the measures \(|\mu|\) and \(dx\) are finite on compact sets, modifications of the \(N\)-functions near zero leave the corresponding Orlicz spaces unchanged; see \cite[Remark 1, p.~591]{cianchi1996continuity}. The growth conditions required in the following examples hold near infinity. By a suitable power extension near zero and convexification, we may therefore assume that \(\Phi,\psi\in\Delta_2\cap\nabla_2\) and \(p_{\psi^*}^{+}<d\) globally; see \cite[Lemmas~2.1.8 and~2.2.1]{harjulehto2019generalized}.
\subsection{Examples of Theorem \ref{Thm1}}
\begin{enumerate}
    \item Let \(\Phi(t)=t^p\), with \(p>1\). Then
\[
\Phi^*(t)\asymp t^{p'},\qquad p'=\frac{p}{p-1}.
\]
Hence \(\mathcal I_{\Phi^*,1}^{\infty}<\infty\) if and only if \(1<p<\frac{d}{d-1}\). By Theorem \ref{Thm1} and the local embedding \(L^p_{\mathrm{loc}}(\Omega)\hookrightarrow L^1_{\mathrm{loc}}(\Omega)\) for \(p>1\), we obtain
\[
\mu=\rho\,dx,\qquad
\rho\in L_{\mathrm{loc}}^p(\Omega),
\quad 1\le p<\frac{d}{d-1}.
\]
This recovers the classical integrability result \cite[Theorem 1(i)]{bogachev1997elliptic}. The range is optimal for signed measures by the necessity part of Theorem \ref{Thm1}. For nonnegative measures, the endpoint \(p=d/(d-1)\) also holds and is optimal within the Orlicz scale (Remark \ref{remk1}).

    \item For \(i\geq1\), define the iterated logarithms by
\[
\log_1 t=\log t,\qquad
\log_{i+1}t=\log(\log_i t).
\]
Let \(k\geq1\) and consider an \(N\)-function satisfying
\[
\Phi(t)\asymp_\infty
t^{\frac{d}{d-1}}
\prod_{i=1}^{k}(\log_i t)^{-1}
(\log_{k+1}t)^{-\beta},
\qquad \beta\in\mathbb R.
\]
Note that 
\[
\Phi^*(t)\asymp_\infty
t^d\prod_{i=1}^{k}(\log_i t)^{d-1}
(\log_{k+1}t)^{\beta(d-1)}.
\]
Consequently, for sufficiently large \(T\),
\[\int_T^\infty
\left(\frac{t}{\Phi^*(t)}\right)^{\frac1{d-1}}dt\asymp
\int_T^\infty
\frac{(\log_{k+1}t)^{-\beta}}
{t\prod_{i=1}^{k}\log_i t}\,dt=
\int_{\log_{k+1}T}^\infty s^{-\beta}\,ds.\]
Thus \(\mathcal I_{\Phi^*,1}^{\infty}<\infty\) if and only if \(\beta>1\). By Theorem \ref{Thm1}, every signed solution of \eqref{eq.1main} under the coefficient assumptions of that theorem admits a density \(\rho\in L^\Phi_{\mathrm{loc}}(\Omega)\) if and only if \(\beta>1\).
Setting \(d_c:=\frac{d}{d-1}\), we obtain, for \(\beta=1+\varepsilon\) with \(\varepsilon>0\),
\[
\begin{aligned}
L^{d_c}_{\mathrm{loc}}(\Omega)\subset
L^{d_c}
\prod_{i=1}^{k}(\log_i L)^{-1}
(\log_{k+1}L)^{-1-\varepsilon}_{\mathrm{loc}}(\Omega)\subset
\bigcap_{1\leq p<d_c}L^p_{\mathrm{loc}}(\Omega).
\end{aligned}
\]
\end{enumerate}
\subsection{Examples of Theorem \ref{Thm2}}
\begin{enumerate}
    \item Let \(\psi(t)=t^q\), with \(q>d\ge 2\). Then
    \[
\gamma(t)\asymp t^{\frac{dq}{d+q}}.
\]
Assume that  
\[
|\mathbf B|\in L^q_{\mathrm{loc}}(\Omega,\mu),\qquad
\mathbf V\in L^{\frac{dq}{d+q}}_{\mathrm{loc}}(\Omega,\mu),\qquad
\nu\in L^{\frac{dq}{d+q}}_{\mathrm{loc}}(\Omega, dx).
\]
Then Theorem \ref{Thm2} yields
\[
\rho\in W^{1,q}_{\mathrm{loc}}(\Omega)
\hookrightarrow C^{0,1-\frac dq}_{\mathrm{loc}}(\Omega).
\]
This recovers \cite[Theorem 1(iii)(b)]{bogachev1997elliptic}. As shown in Section \ref{sec1}, the condition \(q>d\) is optimal for local boundedness in the Lebesgue scale, even for nonnegative measures.
\item  Let \(d\geq3\), \(k\geq1\), and define \(\log_1t=\log t\) and \(\log_{i+1}t=\log(\log_i t)\). Consider an \(N\)-function satisfying
\[
\psi(t)\asymp_\infty
t^d\prod_{i=1}^{k}(\log_i t)^{\alpha_i},
\qquad \alpha_i\in\mathbb R.
\]
Then \(\mathcal I_{\psi,1}^{\infty}<\infty\) if and only if there exists \(j\in\{1,\ldots,k\}\) such that
\[
\alpha_1=\cdots=\alpha_{j-1}=d-1,
\qquad
\alpha_j>d-1.
\]
The associated function \(\gamma\) satisfies
\[
\gamma(t)
\asymp_\infty
t^{d/2}\prod_{i=1}^{k}(\log_i t)^{\alpha_i/2}.
\]
Under this condition, assume that
\[
|\mathbf B|\in L^\psi_{\mathrm{loc}}(\Omega,\mu),
\qquad
\mathbf V\in L^\gamma_{\mathrm{loc}}(\Omega,\mu),
\qquad
\nu\in L^\gamma_{\mathrm{loc}}(\Omega, dx).
\]
Then Theorem \ref{Thm2} yields
\[
\rho\in H^{1,\psi}_{\mathrm{loc}}(\Omega)
\hookrightarrow C^{\varpi_\psi}_{\mathrm{loc}}(\Omega),
\]
where, as \(r\to0^+\),
\[
\varpi_\psi(r)\asymp
\left(\log_j\frac1r\right)^{-\frac{\alpha_j-(d-1)}d}
\prod_{i=j+1}^{k}
\left(\log_i\frac1r\right)^{-\frac{\alpha_i}d}.
\]
The necessity part of Theorem \ref{Thm2} shows that the above condition on the logarithmic exponents \(\alpha_1,\ldots,\alpha_k\) is optimal for local boundedness, even for nonnegative measures.
\end{enumerate}
\section{Discussion and Open Questions}\label{sec7}
Theorem~\ref{Thm1} and Remark~\ref{remk1} establish optimal integrability 
results within the Orlicz scale. In \cite[Section~5.1]{bourabiaa2026schauder}, 
we introduced a class $(\mathcal C)$ of rearrangement-invariant spaces 
for Schauder-type estimates. This motivates the following questions.
\begin{enumerate}
\item For nonnegative solutions $\mu=\rho\,dx$ in the setting of 
Theorem~\ref{Thm1}, we have $\rho\in L^{d_c}_{\mathrm{loc}}(\Omega)$ 
with $d_c=d/(d-1)$; see \cite[Corollary~3.2(i), p.~942]{bogachev2025regularity}. 
What is the optimal rearrangement-invariant space containing the densities 
of all such solutions? In particular, does 
$\rho\in L^{d_c,1}_{\mathrm{loc}}(\Omega)$ (Lorentz space) hold?
\item Let $d\geq3$, $X\in(\mathcal C)$, and let $Y$ be the associated 
space defined in \cite[Section~5.1]{bourabiaa2026schauder} for the 
Riesz potential of order one. Does every measure solution of \eqref{eq.1main} 
with
\[
|\mathbf B|\in X_{\mathrm{loc}}(\Omega,\mu),\qquad
\mathbf V\in Y_{\mathrm{loc}}(\Omega,\mu),\qquad
\nu\in Y_{\mathrm{loc}}(\Omega,dx),
\]
admit a density $\rho\in W^1X_{\mathrm{loc}}(\Omega)\cap C(\Omega)$?
For $X=L^\psi$ and $Y=L^\gamma$, Theorem~\ref{Thm2} provides an 
affirmative answer under its growth assumptions on $\psi$. The question 
is whether these assumptions can be replaced by the abstract conditions 
defining $(\mathcal C)$.
\end{enumerate}
Proposition \ref{lem:regularity:A} establishes the dissipativity of \(\mathcal G_\rho\) in \(L^r(\mu)\) for \(1\leq r\leq d\), whereas Theorem \ref{L^r-uniq} yields uniqueness for \(1<r\leq2\). The main difficulty for \(r>2\) is to extend Lemma \ref{lem:regularity:A} to the case \(r'<2\). For \(d\geq3\), does \(L^r(\mu)\)-uniqueness hold under the same assumptions for every \(2<r\leq d\), including the endpoint \(r=d\)?
\bibliographystyle{abbrv}
\bibliography{refs}
\end{document}